\documentclass{amsart}

\numberwithin{equation}{section}

\usepackage[english]{babel}
\usepackage[letterpaper,top=2cm,bottom=2cm,left=3cm,right=3cm,marginparwidth=1.75cm]{geometry}

\usepackage{amsmath,amssymb,amsthm,mathtools}
\usepackage{mathabx}
\usepackage{enumitem}
\usepackage{mathrsfs}
\usepackage{scalerel,stackengine}
\usepackage{booktabs}
\usepackage{tabularx}
\usepackage{xfrac}
\usepackage{indentfirst}
\usepackage{cases}
\usepackage{graphicx}
\usepackage[colorlinks=true, linkcolor=blue, citecolor=blue, urlcolor=blue]{hyperref}
\usepackage{scalerel,stackengine}
\usepackage{xfrac}

\stackMath

\newcommand{\R}{\mathbb{R}}
\newcommand{\T}{\mathbb{T}}
\newcommand{\Z}{\mathbb{Z}}
\newcommand{\C}{\mathbb{C}}
\newcommand{\nm}[2]{\left\|#1\right\|_{#2}}
\newcommand{\E}{e^{it\Delta}}

\theoremstyle{plain}
\newtheorem{theorem}{Theorem}[section]

\newtheorem{prop}[theorem]{Proposition}
\newtheorem{lemma}[theorem]{Lemma}

\newtheorem{cor}[theorem]{Corollary}
\newtheorem*{conjecture}{Conjecture}

\theoremstyle{definition}

\newtheorem{defn}[theorem]{Definition}
\newtheorem{remark}[theorem]{Remark}

\title[Sobolev norm growth for the 4D cubic NLS on irrational tori]
{Polynomial upper bounds on Sobolev norms for the 4D energy-critical NLS
on irrational tori: the small-energy case}

\author{Xilu Zhu}
\address{Department of Mathematics, University of Michigan, Ann Arbor, MI, USA}
\email{xiluzhu@umich.edu}


\begin{document}

\begin{abstract}
We study the four-dimensional defocusing energy-critical nonlinear Schr\"odinger equation
on a generic irrational torus $\mathbb{T}_\lambda^4$. For every $s>1$,
we prove that the $H^s$ norm of a solution with sufficiently small energy
grows at most polynomially in time. 
Our proof of the growth bound follows the framework developed by
Deng~\cite{Deng19} for the three-dimensional energy-critical
equation and uses the upside-down $I$-method to control a modified energy. However, in four dimensions, we need to introduce a different norm that also sums contributions from local spacetime norms over successive unit-length time intervals. We prove the corresponding long-time Strichartz estimate by a \(TT^*\) argument that uses the genericity of the torus.
\end{abstract}

\maketitle

\tableofcontents

\section{Introduction}

In this paper, we consider the four-dimensional cubic, defocusing nonlinear Schr\"odinger equation,
\begin{align*}
(i\partial_t+\Delta)u=|u|^2u,
\qquad u(0,x)=u_0(x),\quad x\in\mathbb T_\lambda^4,\label{1.1}\tag{1.1}
\end{align*}
where $\mathbb T_\lambda^4$ is a rectangular torus, namely
\[
\mathbb T_\lambda^4
\triangleq\prod_{j=1}^4\bigl(\mathbb R/(\lambda_j\mathbb Z)\bigr),\qquad \lambda=(\lambda_1,\ldots,\lambda_4)\in(0,\infty)^4.
\]
Note that the energy-critical scaling value is 
$$s_c=\frac{d}{2}-\frac{2}{p-1}=1$$
for the d-dimensional NLS 
$$(i\partial_t+\Delta)u=|u|^{p-1}u.$$ 
Therefore, our 4D cubic equation (\ref{1.1}) is \emph{energy-critical}.

Yue~\cite{Yue18} proved that (\ref{1.1})
is globally well-posed in $H^1(\mathbb T_\lambda^4)$ for every choice
of $\lambda$. The solution conserves its mass $\|u(t)\|_{L^2}^2$ and
its energy
\begin{align*}
E_\lambda[u(t)]
=\int_{\mathbb T_\lambda^4}
\left(\frac12|\nabla u(t,x)|^2+\frac14|u(t,x)|^4\right)\,dx.
\end{align*}
These conservation laws give a uniform bound on $\|u(t)\|_{H^1}$.
For $s>1$, persistence of regularity gives
$u\in C(\mathbb R;H^s(\mathbb T_\lambda^4))$ whenever
$u_0\in H^s(\mathbb T_\lambda^4)$. However, this does not give the growth rate of the $H^s$ norm. In this paper, we will follow Deng's framework~\cite{Deng19} to prove a polynomial
upper bound on the growth of $\|u(t)\|_{H^s}$ for small-energy
solutions on almost every rectangular 4D torus $\mathbb T_\lambda^4$. The statement of our main theorem is the following:

\begin{theorem}[Main theorem]
Let $\gamma=10^{-7}$. There exists a Lebesgue zero set $W\subset (\mathbb R^+)^4$ such that for each $\lambda\in(\mathbb R^+)^4-W$ and each $s>1$, there exists a small $\eta=\eta(\lambda,s)>0$ such that every solution $u$ to (\ref{1.1}) with energy $E_\lambda[u]\le\eta^4$ and initial data $u(0)\in H^s(\mathbb{T}^4_\lambda)$ one has that
$$
\|u(t)\|_{H^s(\mathbb{T}^4_\lambda)}
\lesssim
\max\left\{
    \|u(0)\|_{H^s(\mathbb{T}^4_\lambda)},
    |t|^{\frac{s-1}{\gamma}}
\right\}
\qquad \text{for all } t\in\R.
$$
\end{theorem}
\begin{remark}
We choose $\gamma=10^{-7}$ for convenience. The proof leaves room for
a larger value of $\gamma$, which would improve the growth exponent
$(s-1)/\gamma$. Our aim here is to obtain a polynomial bound, so we
have not optimized the parameters.
\end{remark}

\begin{remark}
The irrationality of the torus is essential to our proof due to the Weyl bound in Lemma~4.1 which uses the Diophantine properties of the side lengths. 
\end{remark}

\begin{remark}
By testing the Diophantine condition, we can identify some specific elements of $(\mathbb R^+)^4-W$. Two choices of $\lambda=(\lambda_1,\lambda_2,\lambda_3,\lambda_4)$ are
\[
   \lambda=\left(1,\sqrt[4]{2},\sqrt[4]{3},\sqrt[4]{3/2}\right)
   \quad\text{and}\quad
   \lambda=(1,\sqrt{2/e},2/e,2^{-1/4}).
\]
In the first example, $\lambda_1^2,\ldots,\lambda_4^2$ are algebraic
and linearly independent over $\mathbb Q$. In the second, each ratio
$\lambda_i^2/\lambda_j^2$ with $i\ne j$ is irrational and has finite
irrationality measure.
\end{remark}

\begin{remark}
The small-energy hypothesis is used to close the nonlinear bootstrap.
The increment of the modified energy on a time interval of length
$N^\gamma$ is $O(\eta^4)$ under a bootstrap bound of order $\eta^2$
for that energy. For small $\eta$ this improves the bootstrap bound.
Extending the result to solutions of arbitrary energy would require
additional control of this increment or other methods or tools.
\end{remark}

\subsection{Backgrounds and Main Ideas}
\ \par

The growth of higher Sobolev norms is closely related to \emph{weak
turbulence}, in which nonlinear interactions can transfer energy from
low to high frequencies. For $s>1$, the contribution of frequencies
$|k|\sim K$ to $\|u(t)\|_{H^s}^2$ carries an extra weight of order
$K^{2(s-1)}$ relative to their contribution to the kinetic energy.
Thus even a small amount of energy reaching sufficiently high
frequencies can produce a large increase in the $H^s$ norm.
A natural question is how rapidly energy
can reach high frequencies. 

A first bound on this growth comes from the $H^1$ local theory.
When the local existence time is uniform, iterating the persistence
of regularity estimate gives
\[
 \|u(t)\|_{H^s}\lesssim e^{C|t|}\|u(0)\|_{H^s}.
\]

In the energy-subcritical setting, as an early breakthrough, Bourgain~\cite{Bourgain96} introduced the
high--low method and improved this exponential bound to a polynomial
one for the cubic NLS in two and three dimensions. Later on, polynomial upper bounds have been obtained for a range of equations and geometries. 
For results on Sobolev norm growth for NLS on Euclidean spaces, the
circle, and more general compact manifolds, see~\cite{Bourgain97,Soh11R,Soh11,CKO12,BPTV25,Thirouin17,Zhong08,PTV17}.
For related results on other dispersive equations,
see~\cite{Staffilani97,Soh12,Bourgain99,Delort14,GerardGrellier}.


Closer to the present setting, Deng and Germain~\cite{DG19} treated $|u|^{p-1}u$ on rectangular three-tori for $3<p<5$. They obtained polynomial $H^2$ bounds at arbitrary energy and a better growth exponent for almost every choice of the side lengths. They also noted that their method applies in four dimensions for $2<p<3$~\cite[Remark~1.2]{DG19}. For the four-dimensional cubic equation, J.~Wang~\cite{Wang26} obtained polynomial bounds for smooth solutions on the standard torus with fractional dispersion $|D|^\alpha$ when $\alpha>8/3$.

Energy subcriticality plays an important role in Bourgain's high--low
method. To obtain a polynomial bound on the growth of the $H^s$ norm,
one estimates its increment over a unit time interval. Fix a frequency
cutoff $N$ and split the initial data into low and high frequencies.
The contribution of the high-frequency remainder is then estimated
using Duhamel's formula. In a nonlinear term containing two
high-frequency factors, when estimating, one factor carries the $s$ derivatives, while
the other only needs to be estimated at the energy critical regularity
$s_c$. Since $s_c<1$, the energy bound yields a gain of $N^{s_c-1}$
on this second factor. This frequency gain leads to the unit-time estimate
\[
 \|u(1)\|_{H^s}^2
 \le \|u(0)\|_{H^s}^2
 + C\left(N^{-\theta}\|u(0)\|_{H^s}^2+N^{2(s-1)}\right)
\]
for some $\theta>0$.
Optimizing in $N$ and translating in time, one obtains
\[
 \|u(t+1)\|_{H^s}^2-\|u(t)\|_{H^s}^2
 \lesssim \|u(t)\|_{H^s}^{2(1-\theta)}
\]
for some $\delta>0$.
Iterating this estimate gives a polynomial upper bound for
$\|u(t)\|_{H^s}$. See~\cite[(1.3)]{Deng19} for details.

At energy criticality, $s_c=1$, and the local $X^{s,b}$ estimate
no longer yields a negative power of $N$ from the second
high-frequency factor. Following Deng's approach to the
3D energy-critical NLS~\cite{Deng19}, we seek uniform
control over a long time interval. More
precisely, our goal is to show that, for some $\gamma>0$,
\[
 \|u(t_0)\|_{H^s}\le N^{s-1}
 \quad\Longrightarrow\quad
 \sup_{|h|\le N^\gamma}\|u(t_0+h)\|_{H^s}\lesssim N^{s-1}.
\]
We use the upside-down $I$-method to estimate the increment of the
modified energy $E[\mathcal D_Nu]$ on this time scale. Under the
small-energy assumption, the argument closes by a bootstrap   argument where a long-time linear Strichartz-type result (See Proposition 5.1) is needed.
The passage from the 3D energy-critical NLS (i.e. 3D quintic NLS) to the
4D energy-critical NLS (i.e. 4D cubic NLS) changes how one sums over unit time
intervals. In three dimensions, Deng obtained the required linear
estimate in~\cite[Proposition~2.7]{Deng19} from the long-time
Strichartz estimates of Deng, Germain, and Guth~\cite{DGG17}.
In order to sum over the unit-time intervals $I_m=[m,m+1)$, he applied an one-dimensional Gagliardo--Nirenberg inequality in
time and Bernstein's inequality in space to reduce an
$\ell_m^q L_{t,x}^{q'}$ estimate to a long-time $L_{t,x}^{q'}$ estimate, where $L_{t,x}^{q'}$ denotes the usual spacetime norm of the solution on each unit time interval $I_m$, and $\ell_m^q$ denotes the $\ell^q$ sum of these norms over $m$.
This restricts the unit-time interval summation exponent $q$ to the range for which
the long-time $L_{t,x}^{q'}$ Strichartz estimate holds. In particular, $q>10/3$ if $d=3$ and $q>3$ if $d=4$.

Boratko identified an obstruction to this argument in four
dimensions. In one of the cubic interactions, the highest-frequency
input is bounded on each unit interval by the energy $\eta$ times a frequency
factor, leaving two block norms $B_{2,m}$ and $B_{3,m}$ (See
\cite[(3.140)--(3.145)]{Boratko18}), where $B_{j,m}$ denotes the normalized spacetime
norm of the $j$th input at frequency $K_j$ on the unit time interval
$I_m=[m,m+1)$ and has a similar definition as in (\ref{3.11}). Interpolating with a second
estimate to recover frequency decay gives the product
$(B_{2,m}B_{3,m})^{7/8}$. The arithmetic--geometric mean inequality
then gives
\[
 (B_{2,m}B_{3,m})^{7/8}
 \le \tfrac12\bigl(B_{2,m}^{7/4}+B_{3,m}^{7/4}\bigr).
\]
Thus the argument calls for an $\ell_m^{7/4}$ estimate, whereas the
four-dimensional diagonal long-time Strichartz estimate used in
Deng's argument requires $q>3$ as mentioned before. To address this discrepancy, Boratko
proposed a conjecture of a mixed-norm long-time Strichartz estimate with independent
time and space exponents~\cite[Conjecture~2]{Boratko18}. We give a
counterexample to this conjecture in the appendix. 

Our starting point is to retain the block norm of the highest-frequency
input. Bounding this input uniformly by the energy $\eta$ times a frequency
factor on every unit-time interval $I_m$
discards information about when it is large. The input may be large on only a few time blocks, so using the same bound
on every block can overestimate the sum~\cite{DGG17}. We therefore keep all three
block norms in the cubic estimate. After interpolation, their
contribution can be summed by H\"older's inequality in $m$:
\[
 \sum_m (B_{1,m}B_{2,m}B_{3,m})^{2/3}
 \le
 \prod_{j=1}^3\left(\sum_m B_{j,m}^2\right)^{1/3}.
\]
This is what leads us to use an $\ell_m^2$ sum throughout the
definition of $S_{K,J}$ (See Definition 2.3).

The remaining task is to prove the corresponding linear estimate.
Writing $J_m=J\cap[m,m+1)$, we show that
\[
 \left(\sum_m
   \|e^{it\Delta_\beta}P_K f\|_{L_{t,x}^{q'}(J_m\times\mathbb T^4)}^2
 \right)^{1/2}
 \lesssim K^{2-6/{q'}}\|P_K f\|_{L_x^2},
 \qquad |J|\le K^\gamma,
\]
for ${q'}>3$ and $0<\gamma<1-3/{q'}$ on a \emph{generic} $\beta$ (See (\ref{2.2}) and Proposition 4.2).
We keep ${q'}>3$ on each unit interval and use
a $TT^*$ argument to prove the $\ell_m^2 L_{t,x}^{q'}$ estimate directly.
After localizing to sets
$G_m\subset J_m\times\mathbb T^4$ on which the linear solution is
large, we define $T_Gf=(T_mf)_m$ by
\[
 (T_mf)(t,x)
   =\mathbf 1_{G_m}(t,x)\,e^{it\Delta_\beta}\widetilde P_Kf(x),
\]
where $\widetilde P_K$ is a "thicker" smooth cutoff equal to one on the
frequency support of $P_K$. The $(m,n)$ entry of $T_GT_G^*$ is
\[
 (T_mT_n^*F_n)(t,x)
 =\mathbf 1_{G_m}(t,x)
   \int_{G_n}\mathcal K_K(t-s,x-y)F_n(s,y)\,dy\,ds,
\]
where $\mathcal K_K(\tau,\cdot)$ is the convolution kernel of
$e^{i\tau\Delta_\beta}\widetilde P_K\widetilde P_K^*$. For each $m$, if $|m-n|\lesssim 1$, then these terms are controlled by the
unit-time Strichartz estimate. Otherwise, for time-block separated intervals, we combine
the small measure of the sets $G_m$ and $G_n$ with the kernel bound
on \emph{generic} $\beta$s from~\cite[Proposition~4.6]{DGG17}.
It turns out that the genericity of $\beta$ gives a
better bound on the kernel for separated time blocks.
Thus, the resulting frequency gain absorbs the cost of summing over the
separated intervals. This gives the linear $S_{K,J}$ estimate needed to close the nonlinear bootstrap.

\subsection{Notation}
\ \par
For nonnegative quantities $A$ and $B$, we write $A\lesssim B$ if
$A\le CB$ for some constant $C$, and $A\sim B$ if both $A\lesssim B$
and $B\lesssim A$. The implicit constants may depend on $\lambda$ and
$s$ but are uniform on $\eta$.

We use $\chi$ for a general smooth cutoff. We denote by $\mathbf{1}_E$ the
indicator function of a set $E$, by $|E|$ its measure, and by $\#E$ the
cardinality of a finite set. We write $\widehat f(k)$ for the $k^{\mathrm{th}}$
spatial Fourier coefficient where $k\in\mathbb Z^4$. We also set $\langle z\rangle=(1+|z|^2)^{1/2}$.

After rescaling to the standard torus $\mathbb T^4$, we abbreviate
$L^q_tL^r_x(I\times\mathbb T^4)$ as $L^q_tL^r_x(I)$ and write
$L^p_{t,x}(I)$ when $q=r=p$.

The frequency scales $K,M,N,L,H\dots$ are dyadic numbers in $2^\mathbb N$. Fix a radial function
$\varphi\in C^\infty_c(\R^4)$ equal to $1$ on $|k|\le1$ and supported
in $|k|\le2$. Define as usual the Littlewood-Paley decomposition
$$
\widehat{P_{N}f}(k)=\left[\varphi(k/2N)-\varphi(k/N)\right]\widehat f(k),\ \ N\ge 2,\qquad\qquad
\widehat{P_1f}(k)=\varphi(k)\widehat{f}(k).
$$
Thus $f=\sum_K P_Kf$. Define projections like $P_{\leq N}$ or $P_{\geq N}$ accordingly. For a ball $B=B(k_0,N)$ with radius $N$ centered at points in $(N\mathbb Z)^4$ or a cube $Q=Q(k_0,N)$ with side length $N$ centered  at points in $(N\mathbb Z)^4$, we denote by $P_B$ or $P_Q$ a smooth Fourier cutoff with symbol $\psi((k-k_0)/K)$, where
$\psi\in C^\infty_c(\R^4)$ equals $1$ near the origin and is chosen
so that $\sum_{j\in\mathbb Z^4}\psi(\cdot-j)=1$.
We use $\widetilde P_K$ for a smooth cutoff to a slightly larger
frequency region, chosen so that $\widetilde P_KP_K=P_K$. For a set $E\subset\mathbb Z^4$, we denote the sharp Fourier
projection onto $E$ by $\mathbb P_E$, so that
$$
\widehat{\mathbb P_E f}(k)=\mathbf{1}_E(k)\widehat f(k).
$$
In particular, $\mathbb P_0=\mathbb P_{(0,0,0,0)}$ and $\mathbb P_{\neq 0}=\mathbb P_{\mathbb Z^4-(0,0,0,0)}$.

Fix $s>1$ and choose a smooth radial function
$\theta:\R^4\to[1,\infty)$, nondecreasing in $|\xi|$, such that
$$
\theta(\xi)=
\begin{cases}
1, & |\xi|\le 1,\\
|\xi|^{s-1}, & |\xi|\ge 2.
\end{cases}
$$
For each dyadic $N\ge1$, set $\theta_N(\xi)=\theta(\xi/N)$ and
define the Fourier multiplier $\mathcal D_N$ on $\mathbb T^4$ by
$$
\widehat{\mathcal D_N f}(k)=\theta_N(k)\widehat f(k),
\qquad k\in\mathbb Z^4.
$$

\subsection{Plan of the Paper}
\ \par
In Section~2, we introduce the function spaces used in the proof,
collect the basic linear and nonlinear estimates, and recall global
well-posedness in $H^1$. 

In Section~3, we use the upside-down
$I$-method argument to bound the increment of the modified energy. 

Section~4 establishes the corresponding
linear long-time Strichartz estimate by a $TT^*$ argument. 

In Section~5, we use this estimate and a
bootstrap argument to control the nonlinearity of the solution.

In Section~6, we prove Theorem~1.1 by combining these bounds to control the growth of the $H^s$ norm. 

Finally, the appendix gives a counterexample to the mixed-norm
long-time Strichartz estimate conjectured by Boratko~\cite[Conjecture~2]{Boratko18}.

\section{Preparations}
We convert the rectangular torus $\T^4_\lambda$ to a square torus $\T^4\triangleq(\R/\Z)^4$ by using a change of variables $y_i=\lambda_i x_i$, $1\le i\le 4$, which transforms (\ref{1.1}) into
\begin{align*}
(i\partial_t+\Delta_\beta)u=|u|^2u\qquad\text{on }\R\times\T^4, \label{2.1}\tag{2.1}
\end{align*}
where $\Delta_\beta$ is the \textquotedblleft anisotropic\textquotedblright{} Laplacian:
\begin{align*}
\Delta_\beta\triangleq\beta_1\partial_{x_1}^2+\beta_2\partial_{x_2}^2+\beta_3\partial_{x_3}^2+\beta_4\partial_{x_4}^2,\qquad\beta_i\triangleq\lambda_i^{-2}. \label{2.2}\tag{2.2}
\end{align*}
In these coordinates, the energy becomes
\begin{align*}
E_\beta[u]\triangleq\int_{\T^4}\frac12\sum_{i=1}^4\beta_i|\partial_{x_i}u|^2+\frac14|u|^4\,dx. \label{2.3}\tag{2.3}
\end{align*}

\subsection{Definition of norms}
\ \par
We recall the definitions of various norms used in~\cite{Deng19}.

\begin{defn}[Atomic Spaces $U^p$ and $V^p$]
    Define a partition of $\R$ to be a sequence
$$\mathcal P\triangleq\{t_m\}_{m=0}^M,\qquad-\infty<t_0<t_1<\cdots<t_M\le+\infty.$$
Given $1\le p<\infty$ and a separable Hilbert space $H$, define a $U^p$ atom to be a function $a:\R\to H$ of the form
$$a(t)\triangleq\sum_{m=1}^M1_{[t_{m-1},t_m)}\phi_{m-1},$$
where $\{t_m\}_{m=0}^M$ is a partition of $\R$, $\phi_m\in H$, and
$$\sum_{m=0}^{M-1}\|\phi_m\|_H^p=1.$$
Define the space $U^p(\R;H)$ by the norm
$$\|u\|_{U^p(\R;H)}\triangleq\inf\left\{\sum_{j=1}^\infty|\gamma_j|:u=\sum_{j=1}^\infty\gamma_j a_j,\ \text{each }a_j\text{ is a }U^p\text{ atom}\right\}.$$
Define the space $V^p(\R;H)$ by the norm
$$\|u\|_{V^p(\R;H)}\triangleq\sup_{\mathcal P}\left(\sum_{m=1}^M\|u(t_m)-u(t_{m-1})\|_H^p\right)^{1/p},$$
where one understands $u(+\infty)=0$. Furthermore, we shall restrict to the (closed) subspace of $V^p(\R;H)$ consisting only of right-continuous functions $u$ such that $\lim_{t\rightarrow-\infty}u(t)=0$.
\end{defn}
 
\begin{defn}[Spacetime norms]. Let $s\in\R$ and $u:\R\times\T^4\to\C$. Define the norms
$$\|u\|_{U_\Delta^pH^s}\triangleq\nm{e^{-it\Delta_\beta}u}{U^p(\R;H^s(\T^4))}$$
and
$$\|u\|_{V_\Delta^pH^s}\triangleq\nm{e^{-it\Delta_\beta}u}{V^p(\R;H^s(\T^4))}.$$
Moreover, define
$$\|u\|_{X^s}\triangleq\left(\sum_{k\in\Z^4}\langle k\rangle^{2s}\nm{e^{iQ(k)t}\widehat u(t,k)}{U^2(\R_t,\C)}^2\right)^{\frac12}$$
and
$$\|u\|_{Y^s}\triangleq\left(\sum_{k\in\Z^4}\langle k\rangle^{2s}\nm{e^{iQ(k)t}\widehat u(t,k)}{V^2(\R_t,\C)}^2\right)^{\frac12}$$
where $\widehat u$ denotes the Fourier transform in space, and
$$Q(k)\triangleq\beta_1k_1^2+\beta_2k_2^2+b_3k_3^2+b_4k_4^2\qquad\text{for}\qquad k=(k_1,k_2,k_3,k_4).$$
For any compact interval $I\subset\R$, define also the local-in-time spaces $X^s(I)$ and $Y^s(I)$ by
$$\|u\|_{X^s(I)}\triangleq\inf_{v\equiv u\text{ on }I}\|v\|_{X^s}\qquad\text{and}\qquad
\|u\|_{Y^s(I)}\triangleq\inf_{v\equiv u\text{ on }I}\|v\|_{Y^s}.$$
When $I=[a,b]$, we also abbreviate $X^s[a,b]$ and $Y^s[a,b]$.
\end{defn}

In addition to the $X^r$ and $Y^r$ spaces, we will also use the traditional $X^{s,b}$ norms, namely\\
$$\begin{cases}
    \|u\|_{X^{s,b}}&\displaystyle{=\left(\sum_{k\in\Z^4}\int_\R\langle k\rangle^{2s}\langle\xi+Q(k)\rangle^{2b}|\mathcal F_{t,x}u(k,\xi)|^2\,d\xi\right)^{\frac12}}\\[10pt]
    \|u\|_{X^{s,b}(I)}&\displaystyle{=\inf_{v\equiv u \text{ on }I}\|v\|_{X^{s,b}}}
\end{cases}.$$

Finally, we define a long-time Strichartz norm especially for this four-dimensional problem.

\begin{defn}
For any $N\ge1$ and any finite interval $J$, define
$$\|u\|_{S_{N,J}}=\left(\sum_{m\in\Z}\left(\sup_{p_0\le p\le 12}N^{\frac6{p}-1}\|u\|_{L^{p}_{t,x}([m,m+1]\cap J)}\right)^2\right)^{\frac12}.$$
\end{defn}


\subsection{Linear estimates}
\begin{prop}[Strichartz estimates]
    Let $I$ be a time interval with length $|I|\lesssim1$. We have the following estimates.
    \begin{enumerate}\itshape
\item Homogeneous Strichartz estimates:
\begin{align*}
\nm{\E P_Nf}{L^q_{t,x}(I)}\lesssim N^{2-\frac6q}\|P_Nf\|_{L_x^2} \label{2.4}\tag{2.4}
\end{align*}
for any fixed $q>3$. The same estimate holds whenever $P_\mathcal{B} f$ for any cube/ball $\mathcal{B}$
of side length/radius $N$.
\item Inhomogeneous Strichartz estimates: Let $t_0\in I$ and
\begin{align*}
\mathcal{I} G(t)\triangleq\int_{t_0}^te^{i(t-t')\Delta}G(t')\,dt' \label{2.5}\tag{2.5} 
\end{align*}
be the Duhamel operator. Then for any $q_1>3$ and $1\le q_2<\frac32$, one has
\begin{align*}
\|\mathcal{I} P_NG\|_{L^{q_1}_{t,x}(I)}\lesssim N^{\frac6{q_2}-\frac6{q_1}-2}\|P_NG\|_{L_{t,x}^{q_2}(I)} \label{2.6}\tag{2.6}
\end{align*}
\end{enumerate}
\end{prop}
\begin{proof}
(1) is proved in \cite{KV16} (See also \cite{BD15}); moreover, one also has the estimate
\begin{align*}
\nm{\E P_{\le N}f}{L^q_{t,x}(I)}\lesssim N^{2-\frac6q}\|P_{\le N}f\|_{L_x^2} 
\end{align*}
The corresponding result for $P_\mathcal{B}$ follows from the above inequality and Galilean symmetry.\\
Finally, (\ref{2.5}) follows from the Christ-Kiselev lemma, the Strichartz estimate (\ref{2.4}) and the dual Strichartz estimate
\begin{align*}
\nm{\int_I e^{-is\Delta}P_NG(s)\,ds}{L^2}\lesssim N^{\frac6{q_2}-4}\|P_NG\|_{L^{q_2}_{t,x}(I)}.
\end{align*}
\end{proof}

\begin{prop}[Properties of $X^s$ and $Y^s$ spaces]
We have the following estimates:
\begin{enumerate}\itshape
\item Embeddings:
\begin{align*}
U^p(\R;H)\hookrightarrow V^p(\R;H)\hookrightarrow U^q(\R;H)\hookrightarrow L^\infty(\R;H) 
\end{align*}
for any $1\le p<q<\infty$, and
\begin{align*}
U_\Delta^2H^s\hookrightarrow X^s\hookrightarrow Y^s\hookrightarrow V_\Delta^2H^s. 
\end{align*}
In particular, one has
\begin{align*}
\|u(t)\|_{H_x^s}\lesssim\|u\|_{X^s(I)} \label{2.7}\tag{2.7}
\end{align*}
for any $t\in I$ if $u$ is weakly left continuous in $t$.
\item Linear and Strichartz estimates: For any finite interval $I$ we have
\begin{align*}
\nm{\E f}{X^s(I)}\lesssim\|f\|_{H^s}. \label{2.8}\tag{2.8}
\end{align*}
Moverover, if $|I|\lesssim1$, for all $q>3$ we have the Strichartz estimates
\begin{align*}
\|P_Nu\|_{L^q_{t,x}(I)}\lesssim N^{2-\frac6q}\|P_Nu\|_{U_\Delta^q L^2(I)}
\lesssim N^{2-\frac6q}\|P_Nu\|_{X^0(I)}, \label{2.9}\tag{2.9}
\end{align*}
and the same for $P_Bu$.
\item Duality: For $s\ge0$, $T>0$ and any $u$ we have
\begin{align*}
\|\mathcal{I} u\|_{X^s[t_0,t_0+T)}
\le\sup\left\{\int_{[t_0,t_0+T)\times\T^4}u(t,x)\cdot\overline{v(t,x)}\,dx\,dt:
\|v\|_{Y^{-s}[t_0,t_0+T)}=1\right\} \label{2.10}\tag{2.10},
\end{align*}
where the Duhamel operator $\mathcal{I}$ is defined in (\ref{2.5}).
\end{enumerate}
\end{prop}
\begin{proof}
These proofs are given in \cite{HTT11} and \cite{Deng19} for $\T^3$, the modifications for $\T^4$ are minor.
\end{proof}

\begin{prop}[Basic properties of $X^s$ and $Y^s$ space]
For any $s,r,N$, we have
\begin{enumerate}\itshape
\item $N^r\|P_Nu\|_{X^s}\sim\|P_Nu\|_{X^{s+r}}$ and $N^r\|P_Nu\|_{Y^s}\sim\|P_Nu\|_{Y^{s+r}}$,
\item $\|P_Nu\|_{X^s}\le\|u\|_{X^s}$ and $\|P_Nu\|_{Y^s}\le\|u\|_{Y^s}$.
\end{enumerate}
\end{prop}
\begin{proof}
By definition,
\begin{align*}
N^r\|P_Nu\|_{X^s}
=\left(\sum_{k\in\Z^4}N^{2r}\langle k\rangle^{2s}
\nm{e^{iQ(k)t}\varphi_N(k)\widehat u(k,t)}{U^2(\R_t;\C)}^2\right)^{\frac12} 
\end{align*}
Note that the only indices $k$ which have nonzero summands are those for which $\varphi_N(k)\ne0$, that is
$$\frac N2\le\langle k\rangle\le2N,\qquad\text{that is, }N\sim\langle k\rangle,$$
hence
\begin{align*}
N^r\|P_Nu\|_{X^s}\sim\left(\sum_{k\in\Z^4}\langle k\rangle^{2(s+r)}
\nm{e^{iQ(k)t}\varphi_N(k)\widehat u(k,t)}{U^2(\R_t;\C)}^2\right)^{\frac12}
=\|P_Nu\|_{X^{s+r}}, 
\end{align*}
which proves the first statement. The second follows from observing $\varphi_N(k)\le1$ in the definition of the $X^s$ norm. The same proof applies to $Y^s$.
\end{proof}

\begin{prop}[Properties of $X^{s,b}$ spaces] We have the following estimates:
\begin{enumerate}\itshape
\item For any $s$ and $b$, and any fixed smooth cutoff function $\chi$, we have
\begin{align*}
\|\chi(t)u\|_{X^{s,b}}\lesssim\|u\|_{X^{s,b}}; 
\end{align*}
moreover, let
\begin{align*}
\mathcal{I}'G(t)=\chi(t-m)\int_m^t e^{-i(t-s)\Delta_\beta}G(s)\,ds 
\end{align*}
be the smoothly truncated Duhamel operator, then
\begin{align*}
\|\mathcal{I}'G\|_{X^{s,b}}\lesssim\|G\|_{X^{s,b-1}} \label{2.11}\tag{2.11}
\end{align*}
for any $s$ and any $b\in(\frac12,1)$.
\item The Strichartz estimate
\begin{align*}
\|P_Nu\|_{L^q_{t,x}(I)}\lesssim N^{2-\frac6q}\|u\|_{X^{0,b}} \label{2.12}\tag{2.12}
\end{align*}
holds for any fixed $b>\frac12$ and $q>3$, where $I$ is any interval of length $|I|\lesssim1$. The same estimate is true for $P_\mathcal{B}u$ if $\mathcal{B}$ is any ball/cube of radius $N$.
\item For any fixed $\varepsilon>0$ and any fixed smooth cutoff $\chi$ we have
\begin{align*}
\|\chi(t)u\|_{X^{s,1/4-\varepsilon}}\lesssim\|u\|_{X^s}. \label{2.13}\tag{2.13}
\end{align*}
\end{enumerate}
\end{prop}
\begin{proof}
The proofs of (1) are standard, see \cite{Tao06} section 2.6, for example. \\
In terms of (2), in \cite{Deng19} we have the following transfer principle:
\begin{align*}
\text{If }\nm{\E Pf}{L_t^qL_x^r(I)}\lesssim\|Pf\|_{X^s},
\text{ then }\|Pu\|_{L_t^qL_x^r(I)}\lesssim\|u\|_{X^{s,b}}\text{ when }b>\tfrac12, 
\end{align*}
where $P\in\{P_N,P_\mathcal{B}\}$, which implies the Strichartz estimates (\ref{2.12}) hold. See \cite{Deng19} and \cite{KS02}.\\
Finally, the proof of (3) follows form \cite{Deng19}.
\end{proof}

\subsection{Nonlinear Estimates}
\ \par
Here, we review the existing multilinear estimates for $X^s$/$Y^s$ spaces from \cite{Yue18}.
\begin{prop} [an Improved Bilinear Strichartz Estimate] Let $I$ be an interval with $|I|\lesssim1$. Then for $N_1\ge N_2\ge1$ we have
\begin{align*}
\|P_{N_1}u_1P_{N_2}u_2\|_{L^2_{t,x}(I\times\T^4)}
\lesssim\left(\frac{N_2}{N_1}+\frac1{N_2}\right)^{\frac18}N_2
\|P_{N_1}u_1\|_{Y^0(I)}\|P_{N_2}u_2\|_{Y^0(I)} \label{2.14}\tag{2.14}
\end{align*}
\end{prop}
\begin{proof}
This is Lemma 4.2 in \cite{Yue18}, where the exponent $\kappa$ which appears can be shown to be $\frac18$ by careful calculation.
\end{proof}

\subsection{Global well-posedness in $H^1$}
\ \par
In this subsection, we summarize the existing small-energy global well-posedness result for (\ref{2.1}).
\begin{prop}
Let $\lambda$ and $\eta$ be fixed as in the statement of Theorem 1.1. Given any initial data $f\in H^1(\T^4)$ such that $E[f]\le\eta^4$, there exists a unique solution
$$u\in\bigcap_{T>0}X^1([-T,T])$$
to (\ref{2.1}) with initial data $u(0)=f$. The energy $E[u]$ is conserved, and one has
$$\|u\|_{X^1(I)}\lesssim\eta$$
for any time interval $I$ with $|I|\lesssim1$. Moreover, for any $s>1$, if $f\in H^s(\T^4)$ then $u(t)\in H^s(\T^4)$ for all time, and
$$\|u\|_{X^s(I)}\lesssim\|u(t)\|_{H^s(\T^4)}$$
for any time interval $I$ with $|I|\lesssim1$ and any $t\in I$.
\end{prop}
\begin{proof}
Proposition 4.4 from \cite{Yue18} implies the estimate
\begin{align*}
\|\mathcal{I}(\widetilde u_1\widetilde u_2\widetilde u_3)\|_{X^1[0,T)}
\lesssim\prod_{j=1}^3\|u_j\|_{X^1[0,T)}, \tag{2.15}
\end{align*}
which is then used in the same paper to prove global well-posedness.
\end{proof}

\section{Increment of Energy: the $I-$Method}
\par
In this section, we study the increment of the modified energy $E_\beta[w]$, where we denote $w=\mathcal{D}_Nu$ in this section for convenience. This is similar as what I-team Colliander- Keel-Stafflani-Takaoka-Tao did in spirit (see \cite{CKSTT08},\cite{CKO12}). Note that for technical reasons, we choose to use the upside-down $\mathcal{D}_N$ operator.

Recall from (\ref{2.1}) that we have
\[
 i\partial_tu+\Delta_\beta u=|u|^2u.
\]
Since $w=\mathcal{D}_Nu$, we have
\begin{align*}
 i\partial_tw+\Delta_\beta w
 =\mathcal{D}_N(|u|^2u)=|w|^2w+\left(\mathcal{D}_N(|u|^2u)-|w|^2w\right)\triangleq |w|^2w+R. \label{3.1}\tag{3.1}
\end{align*}
Recall (\ref{2.3}) and we compute the time derivative $\partial_tE_\beta[w]$
\begin{align*}
 \partial_tE_\beta[w]
 &=\operatorname{Re}\sum_{j=1}^4\beta_j
 \int\partial_jw\,\partial_j\overline{w_t}\,dx
 +\operatorname{Re}\int |w|^2w\overline{w_t}\,dx\\
 &=\operatorname{Re}\int(-\Delta_\beta w+|w|^2w)
 \overline{w_t}\,dx\\
 &=\operatorname{Re}\,i\int\overline R(-\Delta w+|w|^2w)\,dx\\
 &=-\operatorname{Im}\int\overline R(-\Delta w+|w|^2w)\,dx,
\end{align*}
where we used (\ref{3.1}).
Consequently,
\begin{align*}
 |E_\beta[w(t_2)]-E_\beta[w(t_1)]|
 \le\left|\int_{t_1}^{t_2}\int(-\Delta_\beta w)\overline R\,dx\,dt\right|+\left|\int_{t_1}^{t_2}\int|w|^2w\overline R\,dx\,dt\right|\triangleq I_1+I_2. \label{3.2}\tag{3.2}
\end{align*}
We first record several estimates used throughout this section.
\begin{lemma}
Let $I$ be a time interval with $|I|\lesssim 1$. Then the following estimates hold.
\begin{enumerate}
\item
\begin{align*}
 \lVert \partial_jP_Hw\rVert_{L^{40/13}_{t,x}(I)}
 \lesssim H^{1/20}\lVert P_Hw\rVert_{X^1(I)}.
 \label{3.3}\tag{3.3}
\end{align*}
\item
\begin{align*}
 \lVert P_Kw\rVert_{L^{80/13}_{t,x}(I)}
 \lesssim K^{1/40}\lVert P_Kw\rVert_{X^1(I)}.
 \label{3.4}\tag{3.4}
\end{align*}
\item
If $\ell(Q)=M$, meaning that the side length of the cube $Q$ is $M$,
and $Q$ is located in an annulus of frequency $H$, where $M\le H$, then
\begin{align*}
 \lVert P_Q\partial_jP_Hw\rVert_{L^{40/13}_{t,x}(I)}
 \lesssim M^{1/20}\lVert P_QP_Hw\rVert_{X^1(I)},
 \label{3.5}\tag{3.5}
\end{align*}
and
\begin{align*}
 \sum_{H\ge M}\ \sum_{\substack{Q\\\ell(Q)=M}}
 \lVert P_QP_Hw\rVert_{X^1(I)}^2
 \lesssim \lVert w\rVert_{X^1(I)}^2.
 \label{3.6}\tag{3.6}
\end{align*}
\item (H\"older inequality for $\mathcal{D}$-multiplier)
\[
 \lVert\mathcal{D}_N(f_1f_2f_3)\rVert_{L^r}
 \lesssim\prod_{j=1}^3\lVert\mathcal{D}_Nf_j\rVert_{L^{r_j}},
 \qquad \frac1r=\frac1{r_1}+\frac1{r_2}+\frac1{r_3}.
\]
\item For every $K$,
\[
 \lVert P_Ku\rVert_{L^p}
 \lesssim \theta_N(K)^{-1}\lVert P_K\mathcal D_N u\rVert_{L^p}.
\]
\end{enumerate}
\end{lemma}

\begin{proof}
(1) and (2) follow from (\ref{2.9}). (4) follows from the Leibniz rule and the definition of $\mathcal{D}_N$. \par
For (3), the first inequality (\ref{3.5}) follows from (\ref{2.9}) and Galilean symmetry; the second inequality (\ref{3.6}) follows from 
\begin{align*}
 &\sum_{\substack{H\\H\ge M}}\ \sum_{\substack{Q\\\ell(Q)=M}}
 \lVert P_QP_Hw\rVert_{X^1}^2=\sum_H\sum_Q\sum_n\langle n\rangle^2
 \bigl\lVert e^{itQ_\beta(n)}\widehat w(t,n)\bigr\rVert_{U_t^2}^2
 |P_H(n)|^2|P_Q(n)|^2\\
 =&\sum_n\langle n\rangle^2
 \bigl\lVert e^{itQ_\beta(n)}\widehat w(t,n)\bigr\rVert_{U_t^2}^2
 \sum_H\sum_Q|P_H(n)|^2|P_Q(n)|^2\lesssim\sum_n\langle n\rangle^2
 \bigl\lVert e^{itQ_\beta(n)}\widehat w(t,n)\bigr\rVert_{U_t^2}^2
 \lesssim\lVert w\rVert_{X^1}^2.
\end{align*}\par
For (5), define the operator $T_{K,N}$ by
\[
 \widehat{T_{K,N}u}(n)
 \triangleq\widetilde\varphi\left(\frac n K\right)
 \frac{\theta_N(K)}{\theta_N(n)}\widehat u(n)
 \triangleq m_{K,N}(n)\widehat u(n),
\]
where $\widetilde\varphi(n/K)$ is a smooth cutoff function supported around the annulus
$|n|\sim K$. Then
\[
 P_Ku=\theta_N(K)^{-1}T_{K,N}(P_K\mathcal D_N u).
\]

Also, since
\[
 |\partial^\alpha \theta_N(n)|\lesssim_\alpha d_N(n)|n|^{-|\alpha|},
\]
we have
\[
 |\partial_n^\alpha m_{K,N}(n)|\lesssim_\alpha |n|^{-|\alpha|}
 \qquad\text{for }|\alpha|\leq3.
\]
Therefore, by the Mikhlin multiplier theorem,
\[
 \lVert T_{K,N}(P_K\mathcal D u)\rVert_{L^p}
 \lesssim\lVert P_K\mathcal D u\rVert_{L^p}.
\]
Finally,
\[
 \lVert P_Ku\rVert_{L^p}
 \lesssim \theta_N(K)^{-1}\lVert P_K\mathcal D u\rVert_{L^p}.
\]
\end{proof}

Now we are ready to prove the following control of the increment of energy in unit time.
\begin{prop}
If $|I|\le 1$ and $t_1,t_2\in I$, suppose $u$ is a solution such that
$\lVert w(0)\rVert_{H^1}\lesssim\eta$. Then
\begin{align*}
 |E_\beta[w(t_2)]-E_\beta[w(t_1)]|
 \lesssim\eta^2\sum_{\substack{L,M\\L\le M}}
 \min\left(1,\frac MN\right)M^{1/10}
 \lVert P_Lw\rVert_{L^{20/3}_{t,x}(I)}
 \lVert P_Mw\rVert_{L^5_{t,x}(I)}, \label{3.7}\tag{3.7}
\end{align*}
uniformly for all $0\le t\le T\le 1$.
\end{prop}

\begin{proof}
First, from the assumptions, we see that
$$\|u(0)\|_{H^1}\lesssim\eta,\qquad\qquad\|u(0)\|_{H^s}\lesssim\eta N^{s-1}.$$
By Proposition 2.9, one gets that
$$\|u\|_{X^1[-1,2]}\lesssim\eta,\qquad\qquad\|u\|_{X^s[-1,2]}\lesssim\eta N^{s-1},$$
which implies $\|w\|_{X^1[-1,2]}\lesssim\eta$. By considering a suitable extension of $u$, we may assume
\begin{align*}
    \|w\|_{X^1}\lesssim\eta. \label{3.8}\tag{3.8}
\end{align*}
Next, we will consider the sextic term and the quartic term in (\ref{3.2}) respectively.\par
\ \underline{Step 1. Consider the sextic term}
\[
 I_2=\int_{t_1}^{t_2}\int|w|^2w\overline R\,dx\,dt.
\]
We perform the dyadic frequency localization and order all frequencies by $N_1\le N_2\le N_3\le N_4\le N_5\le N_6$:
\[
 I_2=\sum_{N_1,\ldots,N_6}I_{2,N_1,\ldots,N_6}.
\]
Without loss of generality, we assume $N_6\gtrsim N$; otherwise,
\[
 R=\mathcal{D}_N(|u|^2u)-|\mathcal{D}_Nu|^2\mathcal{D}_Nu=0.
\]
In this case, denote $N_5=L$ and $N_6=M$ (as two frequencies that will be kept in the final expression). 
Note that
\[
 \frac4{80/13}+\frac1{20/3}+\frac15=1.
\]
Applying H\"older inequality, we get
\[
 I_{2,N_1,\ldots,N_6}
 \lesssim\prod_{j=1}^4
 \lVert P_{N_j}w\rVert_{L^{80/13}_{t,x}}
 \lVert P_Lw\rVert_{L^{20/3}_{t,x}}
 \lVert P_Mw\rVert_{L^5_{t,x}}.
\]
Then, summing over $N_1,\ldots,N_4$ and using (\ref{3.4}) and (\ref{3.8}), we obtain
\begin{align*}
 I_2
 &=\sum_{\substack{L,M\\L\le M}}\sum_{N_1,\ldots,N_4}
 I_{2,N_1,\ldots,N_4,L,M}\lesssim\sum_{\substack{L,M\\L\le M}}
 \left(\prod_{j=1}^4\sum_{N_j}N_j^{1/40}\right)
 \lVert P_Lw\rVert_{L^{20/3}_{t,x}}
 \lVert P_Mw\rVert_{L^5_{t,x}}\\
 &\lesssim\eta^2\sum_{\substack{L,M\\L\le M}}M^{1/10}
 \lVert P_Lw\rVert_{L^{20/3}_{t,x}}
 \lVert P_Mw\rVert_{L^5_{t,x}}.
\end{align*}\par
\ \underline{Step 2. Consider the quartic term}
\begin{align*}
 I_1&=\int_{t_1}^{t_2}\int(-\Delta_\beta w)\overline R\,dx\,dt=\sum_{j=1}^4\beta_j\int_{t_1}^{t_2}\int
 \partial_jw\,\partial_j\overline R\,dx\,dt\\
 &=\sum_{j=1}^4\beta_j\int_{t_1}^{t_2}\int\partial_jw
 \left[\mathcal{D}_N
 \partial_j(|u|^2\overline u)
 -\partial_j(|w|^2\overline w)\right]dx\,dt.
\end{align*}
In each term, exactly two factors carry a derivative and the other two are undifferentiated.
As before, we decompose each factor into dyadic frequency pieces and write
\[
I_1 = \sum_{N_1,\ldots,N_4} I_{1,N_1,\ldots,N_4}.
\]
Let $H_1$ and $H_2$ denote the dyadic frequencies of the two differentiated factors.
Denote the frequencies of the two undifferentiated factors by $L$ and $M$, labeled so that $L \le M$. We now consider two cases:\\
\emph{Case 1: $M\gtrsim\max(H_1,H_2)$}\ \par
In this case, note that
\[
 \frac2{40/13}+\frac1{20/3}+\frac15=1.
\]
By H\"older inequality, we get 
\begin{align*}
 I_{1,H_1,H_2,L,M}
 &\lesssim
 \lVert\partial_jP_{H_1}w\rVert_{L^{40/13}_{t,x}}
 \lVert\partial_jP_{H_2}w\rVert_{L^{40/13}_{t,x}}\lVert P_Lw\rVert_{L^{20/3}_{t,x}}
 \lVert P_Mw\rVert_{L^5_{t,x}}.
\end{align*}
Summing over $H_1,H_2$ and using (\ref{3.3}):
\begin{align*}
 I_1
 &=\sum_{\substack{L,M\\L\le M}}\sum_{H_1,H_2}
 I_{1,H_1,H_2,L,M}\lesssim\eta^2\sum_{\substack{L,M\\L\le M}}
 \left(\sum_HH^{1/20}\right)^2
 \lVert P_Lw\rVert_{L^{20/3}_{t,x}}
 \lVert P_Mw\rVert_{L^5_{t,x}}\\
 &\lesssim\eta^2\sum_{\substack{L,M\\L\le M}}M^{1/10}
 \lVert P_Lw\rVert_{L^{20/3}_{t,x}}
 \lVert P_Mw\rVert_{L^5_{t,x}},
\end{align*}
where we used (\ref{3.8}) and the assumption $\max(H_1,H_2)\lesssim M$ in the last inequality.\\
\emph{Case 2: $M\ll\max(H_1,H_2)$.}\ \par
In this case, we must have
\[
 H_1\sim H_2\triangleq H\gg M\ge L.
\]
Now we further decompose the annulus of $H_1$ (respectively $H_2$)
into cubes $Q$ (respectively $Q'$) with side length $M$. Namely, in this case, we write
$$I_1=\sum_{H_1,H_2,Q,Q',L,M}I_{1,H_1,H_2,Q,Q',L,M}.$$\\
\emph{Case 2.1: $M\gtrsim N$.}\ \par
In this subcase, we have $\min(1,M/N)\sim1$, so it is a little easier.
Applying H\"older as before, together with (\ref{3.5}), we get
\begin{align*}
 I_{1,H_1,H_2,Q,Q',L,M}
 &\lesssim
 \lVert P_Q\partial_jP_{H_1}w\rVert_{L^{40/13}_{t,x}}
 \lVert P_{Q'}\partial_jP_{H_2}w\rVert_{L^{40/13}_{t,x}}\lVert P_Lw\rVert_{L^{20/3}_{t,x}}
 \lVert P_Mw\rVert_{L^5_{t,x}}\\
 &\lesssim M^{1/10}\lVert P_QP_{H_1}w\rVert_{X^1}
 \lVert P_{Q'}P_{H_2}w\rVert_{X^1}
 \lVert P_Lw\rVert_{L^{20/3}_{t,x}}
 \lVert P_Mw\rVert_{L^5_{t,x}}.
\end{align*}
Hence
\begin{align*}
 I_1
 &=\sum_{L,M}\sum_{H_1,H_2,Q,Q'}I_{1,H_1,H_2,Q,Q',L,M}\\
 &\lesssim\sum_{L,M}M^{1/10}
 \left(\sum_{H,Q,Q'}
 \lVert P_QP_{H_1}w\rVert_{X^1}
 \lVert P_{Q'}P_{H_2}w\rVert_{X^1}\right)
 \lVert P_Lw\rVert_{L^{20/3}_{t,x}}
 \lVert P_Mw\rVert_{L^5_{t,x}}\\
 &\lesssim\eta^2\sum_{\substack{L,M\\L\le M}}M^{1/10}
 \lVert P_Lw\rVert_{L^{20/3}_{t,x}}
 \lVert P_Mw\rVert_{L^5_{t,x}},
\end{align*}
where we used (\ref{3.6}) and (\ref{3.8}) in the last inequality.\\
\emph{Case 2.2: $M\ll N$.}\ \par
In this subcase, we must have
\[
 L\le M\ll N,\qquad H_1\sim H_2\sim H,\qquad H\gtrsim N,
 \qquad M\ll H.
\]
Since $L\le M\ll N$, we can simplify $I_{1,H_1,H_2,Q,Q',L,M}$
as a finite sum with $O(1)$ terms, where each term has the form
\begin{align*}
 \sum_{j=1}^4\beta_j\int_{t_1}^{t_2}\int
 P_{\widetilde Q}P_{\widetilde H}\partial_jw\,
 [\mathcal{D}_N,G]P_{\widetilde Q}P_{\widetilde H}
 \partial_j\widetilde u\,dx\,dt,
 \label{3.9}\tag{3.9}
\end{align*}
where
\[
 \widetilde Q\in\{Q,Q'\},\qquad
 \widetilde H\in\{H_1,H_2\},\qquad
 \widetilde u\in\{u,\overline u\},\qquad
 G=(\widetilde{P_Lu})(\widetilde{P_Mu}),
\]
and
\[
 [\mathcal{D}_N,G]v=\mathcal{D}_N(Gv)-G\mathcal{D}_Nv.
\]

We now recall the bilinear Coifman--Meyer multiplier theorem on
$\T^4$, which follows from its Euclidean counterpart by transference principle. Let $a$ be a bounded function on $\R^4\times\R^4$, smooth away from $(0,0)$, and suppose that for all multi-indices $\alpha,\beta$ and all $(\xi,\eta)\ne(0,0)$,
\begin{align*}
|\partial_\xi^\alpha\partial_\eta^\beta a(\xi,\eta)|
\le C_{\alpha,\beta}(|\xi|+|\eta|)^{-|\alpha|-|\beta|}. \label{3.10}\tag{3.10}
\end{align*}
If we define
$$
T_a(f,g)(x)
\triangleq\sum_{k,\ell\in\Z^4}
e^{2\pi i(k+\ell)\cdot x}\,
a(k,\ell)\widehat f(k)\widehat g(\ell),
$$
then, for $1<p,q<\infty$ and $1/r=1/p+1/q$, we have
$$
\nm{T_a(f,g)}{L^r(\T^4)}
\lesssim \nm{f}{L^p(\T^4)}\nm{g}{L^q(\T^4)}.
$$

Note that, if $v=P_{\widetilde Q}P_{\widetilde H}\partial_j\widetilde u$,
then $\widehat v$ is supported in $|k|\sim H$, and $\widehat G$ is supported
in $|k|\lesssim M$. Thus
\begin{align*}
 \widehat{[\mathcal{D}_N,G]v}(k)
 &=\sum_m\chi_1\!\left(\frac kH\right)
 \chi_2\!\left(\frac mM\right)
 \left[\theta_N(k)
 -\theta_N(k-m)\right]
 \widehat v(k-m)\widehat G(m)\\
 &=\sum_m\chi_1\!\left(\frac kH\right)
 \chi_2\!\left(\frac mM\right)
 \frac{\theta_N(k)-\theta_N(k-m)}{\theta_N(k-m)}
 \widehat{\mathcal{D}_Nv}(k-m)\widehat G(m),
\end{align*}
where $\chi_1(z)$ is smooth cutoff function supported in $|z|\sim1$ and $\chi_2 (z)$ is smooth cutoff function supported in $|z|\lesssim 1$. Furthermore,
\[
 \frac{\theta_N(k)-\theta_N(k-m)}{\theta_N(k-m)}
 =\sum_{j=1}^4m_j\int_0^1
 \frac{\partial_j\theta_N(k-\rho m)}{\theta_N(k-m)}\,d\rho.
\]
Let $\xi=k-m$ and $\eta=m$. Then $\xi\sim H$, $\eta\ll N$, and
$\xi+\rho\eta\sim H$ for $\rho\in[0,1]$. The preceding expression equals
\begin{align*}
 \sum_{j=1}^4m_j\int_0^1
 \frac{\partial_j\theta_N(\xi+\rho\eta)}{\theta_N(\xi)}\,d\rho
 &=\sum_{j=1}^4\frac{m_j}{H}
 \left[H\int_0^1
 \frac{\partial_j\theta_N(\xi+\rho\eta)}{\theta_N(\xi)}\,d\rho\right]\triangleq\sum_{j=1}^4\frac{m_j}{H}a_j(\xi,\eta).
\end{align*}
Then, it's not hard to verify that such $a(\xi,\eta)$ satisfies (\ref{3.10}) by noticing that if $\xi>N$, then
\[
 \theta_N(\xi)\sim\left|\frac\xi N\right|^{s-1},\qquad
 \partial_j\theta_N(\xi)\sim\frac1N\left|\frac\xi N\right|^{s-2},
 \qquad
 \partial_{ij}\theta_N(\xi)\sim\frac1{N^2}\left|\frac\xi N\right|^{s-3}.
\]

Therefore, we can apply the above Coifman--Meyer theorem to obtain
\[
 \lVert[\mathcal D_N,G]v\rVert_{L_{t,x}^{40/27}}
 \lesssim \frac{M}{H}
 \lVert\mathcal D_Nv\rVert_{L_{t,x}^{40/13}}
 \lVert G\rVert_{L_{t,x}^{20/7}}.
\]
In addition, we have the further control 
$$\begin{cases}
 \lVert\mathcal D_Nv\rVert_{L_{t,x}^{40/13}}
 \lesssim M^{1/20}\lVert P_{\widetilde Q}P_{\widetilde H}w\rVert_{X^1}\\
 \lVert G\rVert_{L_{t,x}^{20/7}}
 \lesssim \lVert \widetilde{P_L u}\rVert_{L_{t,x}^{20/3}}
             \lVert \widetilde{P_M u}\rVert_{L_{t,x}^{5}}
 =\lVert P_Lw\rVert_{L_{t,x}^{20/3}}
             \lVert P_Mw\rVert_{L_{t,x}^{5}}
\end{cases},$$
since $L\le M\ll N$ and $\mathcal D_Nu=u$ at these frequencies. These imply
\begin{align*}
 |(\ref{3.9})|
 &\lesssim \lVert P_{\widetilde Q}P_{\widetilde H}\partial_j w\rVert_{L_{t,x}^{40/13}}
            \lVert[\mathcal D_N,G]v\rVert_{L_{t,x}^{40/27}}\\
 &\lesssim \frac{M}{H}M^{1/20}\lVert P_QP_{H_1}w\rVert_{X^1}\,
       M^{1/20}\lVert P_{Q'}P_{H_2}w\rVert_{X^1}
       \lVert P_Lw\rVert_{L_{t,x}^{20/3}}
       \lVert P_Mw\rVert_{L_{t,x}^{5}}.
\end{align*}
It follows that
\begin{align*}
 I_1
 &\lesssim \sum_{\substack{L,M\\L\le M}}
    \frac{M}{H}M^{1/10}
    \lVert P_Lw\rVert_{L_{t,x}^{20/3}}
    \lVert P_Mw\rVert_{L_{t,x}^{5}}\,
    \biggl(\sum_{H,Q,Q'}
      \lVert P_QP_Hw\rVert_{X^1}
      \lVert P_{Q'}P_{H_2}w\rVert_{X^1}\biggr)\\
 &\lesssim \eta^2\sum_{\substack{L,M\\L\le M}}
    \min\biggl(1,\frac{M}{N}\biggr)M^{1/10}
    \lVert P_Lw\rVert_{L_{t,x}^{20/3}}
    \lVert P_Mw\rVert_{L_{t,x}^{5}},
\end{align*}
where we used (\ref{3.6}), (\ref{3.8}) and $H\gtrsim N$ in the last inequality.
\end{proof}

Now, let's consider the long-time increment of this energy. For simplicity, if $|I|\le 1$ and $T\le N^\gamma$, then we denote
\begin{align*}
 B_{K,I}=\sup_{p_0\le p\le12}
 K^{6/p-1}\lVert P_Kw\rVert_{L^p(I)}, \label{3.11}\tag{3.11}
\end{align*}
and
\begin{align*}
A_K(T)=\sup_{J\subset[0,T],\,|J|\le K^\gamma}\|P_K\mathcal{D}_Nu\|_{S_{K,J}}.\label{3.12}\tag{3.12}
\end{align*}
It turns out that we can further rewrite the control of (long-time) increment of energy in the following form:
\begin{cor}
Let $N\ge 1$ be fixed. Suppose $u$ is a solution to (\ref{2.1}) on $\R\times\T^4$ such that
$$\sup_{0\le t\le T}\|\mathcal{D}_Nu(t)\|_{H^1}\lesssim \eta,\qquad T\le N^\gamma.$$
Then we have
\begin{align*}
 |E_\beta[w(t)]-E_\beta[w(0)]|
 \lesssim\eta^2\left[\sum_{K\atop K<N}\left(\frac{K}{N}\right)^{\frac{1}{10}-\gamma}A_K(T)^2+\sum_{K\atop K\ge N}A_K(T)^2\right],\label{3.13}\tag{3.13}
\end{align*}
uniformly for all $0\le t\le T$.
\end{cor}

\begin{proof}
First, we note that
\[
 \lVert P_Lw\rVert_{L_{t,x}^{20/3}}\le L^{1/10}B_{L,I},
 \qquad
 \lVert P_Mw\rVert_{L_{t,x}^{5}}\le M^{-1/5}B_{M,I}.
\]
Consequently,
\begin{align*}
 M^{1/10}\lVert P_Lw\rVert_{L^{20/3}}
                 \lVert P_Mw\rVert_{L^5}
 &\le M^{1/10}L^{1/10}M^{-1/5}B_{L,I}B_{M,I}=\biggl(\frac{L}{M}\biggr)^{1/10}B_{L,I}B_{M,I}.
\end{align*}
Now, if $|I|\lesssim 1$ and $t_1,t_2\in I$, then we use the AM–GM inequality to control the increment as  
\begin{align*}
 |E_\beta[w(t_2)]-E_\beta[w(t_1)]|
 &\lesssim\eta^2\sum_{\substack{L,M\\L\le M}}
     \min\biggl(1,\frac{M}{N}\biggr)
     \biggl(\frac{L}{M}\biggr)^{1/10}B_{L,I}B_{M,I}\\
 &\lesssim\eta^2\sum_{\substack{L,M\\L\le M}}
     \min\biggl(1,\frac{M}{N}\biggr)
     \biggl(\frac{L}{M}\biggr)^{1/10}B_{L,I}^2+\eta^2\sum_{\substack{L,M\\L\le M}}
     \min\biggl(1,\frac{M}{N}\biggr)
     \biggl(\frac{L}{M}\biggr)^{1/10}B_{M,I}^2.
\end{align*}
The second sum is
\[
 \sum_M\min\biggl(1,\frac{M}{N}\biggr)B_{M,I}^2
       \sum_{L\le M}\biggl(\frac{L}{M}\biggr)^{1/10}
 \lesssim\sum_M\min\biggl(1,\frac{M}{N}\biggr)B_{M,I}^2.
\]
For the first sum, we have
\begin{align*}
 &\sum_LB_{L,I}^2\sum_{M\ge L}
    \min\biggl(1,\frac{M}{N}\biggr)
    \biggl(\frac{L}{M}\biggr)^{1/10}\\
 &\quad=\sum_{L\ge N}B_{L,I}^2
          \sum_{M\ge L}\biggl(\frac{L}{M}\biggr)^{1/10}+\sum_{L<N}B_{L,I}^2
          \sum_{L\le M<N}\frac{M}{N}\biggl(\frac{L}{M}\biggr)^{1/10}
       +\sum_{L<N}B_{L,I}^2
          \sum_{M\ge N}\biggl(\frac{L}{M}\biggr)^{1/10}\\
 &\quad\lesssim\sum_{L\ge N}B_{L,I}^2
       +\sum_{L<N}B_{L,I}^2\frac{L^{1/10}}{N}N^{9/10}
       +\sum_{L<N}B_{L,I}^2\biggl(\frac{L}{N}\biggr)^{1/10}\lesssim\sum_{L\ge N}B_{L,I}^2
       +\sum_{L<N}B_{L,I}^2\biggl(\frac{L}{N}\biggr)^{1/10}\\
 &\quad=\sum_L\min\biggl(1,\frac{L}{N}\biggr)^{1/10}B_{L,I}^2.
\end{align*}
Thus we obtain
\[
 |E_\beta[w(t_2)]-E_\beta[w(t_1)]|
 \lesssim\eta^2\sum_K\min\biggl(1,\frac{K}{N}\biggr)^{1/10}B_{K,I}^2,
 \qquad |I|\le1,\quad t_1,t_2\in I.
\]

Next, denote $I_m=[m,m+1]\cap[0,T]$ and sum $\Delta E_\beta$ over $m$.
Then
\begin{align*}
 |E_\beta[w(T)]-E_\beta[w(0)]|
 &\lesssim\eta^2\sum_K
       \min\biggl(1,\frac{K}{N}\biggr)^{1/10}\sum_mB_{K,I_m}^2.
\end{align*}
When $K\ge N$,
\[
 \sum_mB_{K,I_m}^2
 =\lVert P_Kw\rVert_{S_{K,[0,T]}}^2\le A_K(T)^2.
\]
When $K<N$, we divide $[0,T]$ into intervals $J_1,\ldots,J_{n_K}$
of length at most $K^\gamma$, where we have
\[
 n_K\le1+\frac{T}{K^\gamma}\lesssim\biggl(\frac{N}{K}\biggr)^\gamma.
\]
Therefore,
\[
 \sum_mB_{K,I_m}^2
 \lesssim\sum_{j=1}^{n_K}\lVert P_Kw\rVert_{S_{K,J_j}}^2
 \le n_KA_K(T)^2
 \lesssim\biggl(\frac{N}{K}\biggr)^\gamma A_K(T)^2.
\]
It follows that for any $0\le t\le T$, we obtain
\begin{align*}
 |E_\beta[w(t)]-E_\beta[w(0)]|
 &\lesssim\eta^2\biggl[
       \sum_{K\ge N}A_K(T)^2
       +\sum_{K<N}\biggl(\frac{K}{N}\biggr)^{1/10}
                    \biggl(\frac{N}{K}\biggr)^\gamma A_K(T)^2\biggr]\\
 &=\eta^2\biggl[
       \sum_{K<N}\biggl(\frac{K}{N}\biggr)^{1/10-\gamma}A_K(T)^2
       +\sum_{K\ge N}A_K(T)^2\biggr]\\
\end{align*}

\end{proof}

\section{A General Long-Time Strichartz Estimate: The $TT^*$ Method}\par
In this section, we use the $TT^*$ method to prove the long-time Strichartz estimate needed for the bootstrap argument. We begin with a pointwise bound for the kernel $\mathcal{K}_K$.
\begin{lemma}
Assume that $\beta$ is chosen generically. Let
\begin{align*}
\mathcal{K}_K(t,x)
=\sum_{n\in\mathbb{Z}^4}
 \psi\!\left(\frac{n}{K}\right)
 e^{i\left(n\cdot x-tQ_\beta(n)\right)},\label{4.1}\tag{4.1}
\end{align*}
where $\psi(x)$ is a smooth cutoff function supported in $|x|\lesssim1$.
Then, for every $\varepsilon>0$, if $\frac{1}{K}\lesssim |t|<K$, then we have
\begin{align*}
\lVert\mathcal{K}_K(t,\cdot)\rVert_{L^\infty_x}
\lesssim_{\varepsilon}K^{\frac52+\varepsilon}|t|^{\frac14}.\label{4.2}\tag{4.2}
\end{align*}
\end{lemma}
\begin{proof}
    It follows from Proposition 4.6 in \cite{DGG17} by using the Weyl bounds. 
\end{proof}
\begin{prop}
Assume that $\beta$ is chosen generically. Fix $p>3$. For every
$0<\gamma<\min(1,1-\frac3p)$ and every $|J|\leq K^\gamma$,
we have
\begin{align*}
\left(\sum_m
 \lVert e^{it\Delta_\beta}P_Kf\rVert_{L^p(I_m\cap J)}^2
\right)^{1/2}
\lesssim_{p,\gamma,\beta}
 K^{2-\frac6p}\lVert P_Kf\rVert_{L^2},\label{4.3}\tag{4.3}
\end{align*}
where $I_m\triangleq[m,m+1]$.
\end{prop}

\begin{proof}
Denote $w(t,x)=e^{it\Delta_\beta}P_Kf$.
Without loss of generality, assume
$\lVert P_Kf\rVert_{L^2_x}=1$.
For auxiliary reasons, we pick $r$ such that
\begin{align*}
3<r<p,\qquad
\gamma<1-\frac rp,\qquad
\frac54\gamma<\frac32-\frac rp. \label{4.4}\tag{4.4}
\end{align*}
We decompose the space-time domain $(I_m\cap J)\times\mathbb{T}^4$
by
\[
E_m\triangleq
\bigl\{(t,x)\in(I_m\cap J)\times\mathbb{T}^4:
       |w(t,x)|>K^{3/2}\bigr\}.
\]
Then, by Chebyshev, we get
\begin{align*}
|E_m|
&\leq K^{-\frac{3r}{2}}
 \int_{(I_m\cap J)\times\mathbb{T}^4}|w(t,x)|^r\,dt\,dx\leq K^{-\frac{3r}{2}}K^{2r-6}
=K^{\frac r2-6}.\label{4.5}\tag{4.5}
\end{align*}

\noindent\underline{Step 1. Consider the integral on the domain $E_m^c$.}\par
On $E_m^c$, we have $|w|<K^{3/2}$. Therefore, $\displaystyle{|w|^p=|w|^{p-r}|w|^r\leq K^{\frac32(p-r)}|w|^r},$ which gives
\[
\displaystyle{\lVert\mathbf{1}_{E_m^c}w\rVert_{L^p}^p
\lesssim K^{\frac32(p-r)}\int_{I_m\cap J}|w|^r
\lesssim K^{\frac32(p-r)}K^{2r-6}},
\]
and hence
\[
\displaystyle{\lVert\mathbf{1}_{E_m^c}w\rVert_{L^p}
\lesssim K^{\frac{3}{2p}(p-r)+\frac{2r-6}{p}}}.
\]
Now take the $\ell^2$ sum over $m$. Since $|J|\leq K^\gamma$,
we have
\begin{align*}
\left(\sum_m
 \lVert\mathbf{1}_{E_m^c}w\rVert_{L^p}^2
\right)^{1/2}
&\lesssim K^{\gamma/2}
 K^{\frac32(1-\frac rp)+\frac{2r-6}{p}}=K^{2-\frac6p}K^{-\frac12(1-\frac rp-\gamma)}
\lesssim K^{2-\frac6p},\label{4.6}\tag{4.6}
\end{align*}
where we used $\gamma<1-\frac rp$ in (\ref{4.4}).

\noindent\underline{Step 2. Consider the integral on the domain $E_m$.}\par
In this case, we define the operator
\[
\begin{aligned}
T_G:L^2_x&\longrightarrow\ell^2_m L^p_{t,x},\\
h&\longmapsto
 \bigl(\mathbf{1}_{G_m}(t,x)e^{it\Delta_\beta}\widetilde{P}_Kh\bigr)_m,
\end{aligned}
\]
where $G=(G_m)_m$ is a sequence of subsets of
$(I_m\cap J)\times\mathbb{T}^4$ such that
$|G_m|\lesssim K^{\frac r2-6}$ for all $m$ and
$\widetilde{P}_K$ is “thicker” than $P_K$. Namely, $\widetilde P_K$ is a smooth Fourier cutoff whose symbol is
identically equal to $1$ on the support of the symbol of $P_K$. Now, it suffices to show that
\begin{align*}
\lVert T_Gh\rVert_{\ell^2_m L^p_{t,x}}
\lesssim K^{2-\frac6p}\lVert h\rVert_{L^2_x}.
\end{align*}
Indeed, if this is the case, then for every
$g=P_Kf\in L^2_x$, we pick
\[
G_m=E_m=\bigl\{|e^{it\Delta_\beta}P_Kf|>K^{3/2}\bigr\},
\]
and get
\[
\lVert T_{E_m}g\rVert_{\ell^2_m L^p_{t,x}}
\lesssim K^{2-\frac6p}\lVert g\rVert_{L^2_x}.
\]
Namely, this is
\begin{align*}
\left(\sum_m
 \lVert\mathbf{1}_{E_m}e^{it\Delta_\beta}P_Kf
       \rVert_{L^p(I_m\cap J)}^2
\right)^{1/2}
\lesssim K^{2-\frac6p}\lVert P_Kf\rVert_{L^2_x},\label{4.7}\tag{4.7}
\end{align*}
which is our desire estimate.

To prove this, we use the $TT^*$ method. Therefore, it suffices
to show that
\begin{align*}
\lVert T_GT_G^*\rVert_{\ell^2L^{p'}\to\ell^2L^p}
\lesssim K^{4-\frac{12}{p}}. \label{4.8}\tag{4.8}
\end{align*}
First, let us compute the expression of the adjoint operator
$T_G^*:\ell^2_mL^{p'}_{t,x}\to L^2_x$.
Using the definition
\[
\langle T_Gf,F\rangle_{\ell^2_mL^p,\,\ell^2_mL^{p'}}
=\langle f,T_G^*F\rangle_{L^2_x},
\]
it's easy to see that
\[
T_G^*F=T_G^*((F_n)_n)
=\sum_n\int_{J_n}
 \widetilde{P}_K e^{-is\Delta_\beta}(\mathbf{1}_{G_n}F_n)(s)\,ds,
\]
where for convenience we denote $J_n\triangleq I_n\cap J$ for the rest of this section. Therefore,
\[
\begin{aligned}
(T_GT_G^*F)_m(t)
&=\mathbf{1}_{G_m}(t)e^{it\Delta_\beta}\widetilde{P}_K
 \left[\sum_n\int_{J_n}
 \widetilde{P}_K e^{-is\Delta_\beta}(\mathbf{1}_{G_n}F_n)(s)\,ds\right]\\
&=\mathbf{1}_{G_m}(t)
 \sum_n\int_{J_n}
 e^{i(t-s)\Delta_\beta}\widetilde{P}_K^2
 (\mathbf{1}_{G_n}F_n)(s,x)\,ds.
\end{aligned}
\]
In particular,
\[
\begin{aligned}
(T_GT_G^*)_{mn}F_n(t,x)
&=\mathbf{1}_{G_m}(t,x)
 \int_{J_n}e^{i(t-s)\Delta_\beta}\widetilde{P}_K^2
 (\mathbf{1}_{G_n}F_n)(s,x)\,ds\\
&=\mathbf{1}_{G_m}(t,x)
 \int_{J_n}\int_{\mathbb{T}^4}
 \mathcal{K}_K(t-s,x-y)(\mathbf{1}_{G_n}F_n)(s,y)\,dy\,ds,
\end{aligned}
\]
where we denote
\[
(e^{i(t-s)\Delta_\beta}\widetilde{P}_K^2g)(x)
=\int_{\mathbb{T}^4}\mathcal{K}_K(t-s,x-y)g(y)\,dy.
\]
with
\[
\mathcal{K}_K(t,x)
=\sum_{n\in\mathbb{Z}^4}
 e^{ix\cdot n+itQ_\beta(n)}\psi\!\left(\frac nK\right),
\]
where $\psi(x)$ is a smooth cutoff function supported in $|x|\lesssim1$. Next, we denote
\[
\begin{aligned}
T_{G,m}:L^2_x&\longrightarrow L^p_{t,x},\\
h&\longmapsto (T_Gh)_m.
\end{aligned}
\]
Then
\[
\begin{aligned}
T_{G,m}^*:L^{p'}_{t,x}&\longrightarrow L^2_x,\\
F&\longmapsto
 \int_{J_m}\widetilde{P}_Ke^{-is\Delta_\beta}
 (\mathbf{1}_{G_m}F)(s,x)\,ds.
\end{aligned}
\]
By Strichartz on a unit interval, we see that
\[
\lVert T_{G,m}^*\rVert_{L^{p'}_{t,x}\to L^2_x}
=\lVert T_{G,m}\rVert_{L^2_x\to L^p_{t,x}}
\lesssim K^{2-\frac6p}.
\]
Furthermore, denote $A=T_GT_G^*$, and let
$A_{mn}=(T_GT_G^*)_{mn}$ be the operator such that
\[
(A_{mn}F)(t,x)
=\mathbf{1}_{G_m}(t,x)
 \int_{J_n}e^{i(t-s)\Delta_\beta}\widetilde{P}_K^2
 \mathbf{1}_{G_n}(s,x)F(s,x)\,ds.
\]
Then
\[
(T_GT_G^*F)_m=\sum_n A_{mn}F_n
\qquad\text{for all }F\in\ell^2_mL^{p'}_{t,x},
\]
and
\[
\begin{aligned}
\lVert A_{mn}\rVert_{L^{p'}\to L^p}
&=\lVert T_{G,m}T_{G,n}^*\rVert_{L^{p'}_{t,x}\to L^p_{t,x}}\leq
 \lVert T_{G,m}\rVert_{L^2_x\to L^p_{t,x}}
 \lVert T_{G,n}^*\rVert_{L^{p'}_{t,x}\to L^2_x}
=K^{4-\frac{12}{p}}.
\end{aligned}
\]
Next fix a constant $C_W$ such that when $\frac{C_W}{K}\le t\le K$ the bound (\ref{4.2}) holds. Now, we decompose $A=A^{(1)}+A^{(2)}$, where
\[
\begin{cases}
A^{(1)}_{mn}=A_{mn}\mathbf{1}_{[|m-n|<2C_W]},\\
A^{(2)}_{mn}=A_{mn}\mathbf{1}_{[|m-n|\geq 2C_W]}.
\end{cases}
\]
For $A^{(1)}$, we have
\begin{align*}
&\lVert A^{(1)}\rVert_{\ell^2L_{t,x}^{p'}\to\ell^2L_{t,x}^p}
=\sup_{F\ne0}
 \frac{\lVert A^{(1)}F\rVert_{\ell^2L_{t,x}^p}}
      {\lVert F\rVert_{\ell^2L_{t,x}^{p'}}}=\sup_{F\ne0}
 \frac{\left(\sum_m\left\lVert
 \sum_n A^{(1)}_{mn}F_n\right\rVert_{L_{t,x}^p}^2\right)^{1/2}}
      {\left(\sum_n\lVert F_n\rVert_{L_{t,x}^{p'}}^2\right)^{1/2}}\\
\leq&\sup_{F\ne0}
 \frac{\left(\sum_m\left(
 \sum_{\substack{n\\|n-m|<2C_W}}
 \lVert A_{mn}F_n\rVert_{L_{t,x}^p}\right)^2\right)^{1/2}}
      {\left(\sum_n\lVert F_n\rVert_{L_{t,x}^{p'}}^2\right)^{1/2}}\leq\sup_{F\ne0}
 \frac{K^{4-\frac{12}{p}}
 \left(\sum_m\left(
 \sum_{\substack{n\\|n-m|<2C_W}}
 \lVert F_n\rVert_{L_{t,x}^{p'}}\right)^2\right)^{1/2}}
      {\left(\sum_n\lVert F_n\rVert_{L_{t,x}^{p'}}^2\right)^{1/2}}\\
\lesssim&\sup_{F\ne0}
 \frac{K^{4-\frac{12}{p}}
 \left(\sum_m\sum_{\substack{n\\|n-m|<2C_W}}
 \lVert F_n\rVert_{L_{t,x}^{p'}}^2\right)^{1/2}}
      {\left(\sum_n\lVert F_n\rVert_{L_{t,x}^{p'}}^2\right)^{1/2}}\lesssim\sup_{F\ne0}
 \frac{K^{4-\frac{12}{p}}
 \left(\sum_n\lVert F_n\rVert_{L_{t,x}^{p'}}^2\right)^{1/2}}
      {\left(\sum_n\lVert F_n\rVert_{L_{t,x}^{p'}}^2\right)^{1/2}}
=K^{4-\frac{12}{p}},
\end{align*}
where we used $2C_W<+\infty$ in the second last inequality. Thus we obtain
\begin{align*}
\lVert A^{(1)}\rVert_{\ell^2L_{t,x}^{p'}\to\ell^2L_{t,x}^p}
\lesssim K^{4-\frac{12}{p}}. \label{4.9}\tag{4.9}
\end{align*}
For $A^{(2)}$, we use the convolution-kernel representation of
$A_{mn}$ and estimate as follows:
\begin{align*}
\lVert A_{mn}F_n\rVert_{L_{t,x}^p}
&\leq |G_m|^{1/p}
 \left|\int_{J_n}\int_{\mathbb{T}^4}
 \mathcal{K}_K(t-s,x-y)(\mathbf{1}_{G_n}F_n)(s,y)
 \,dy\,ds\right|\\
&\leq |G_m|^{1/p}
 \iint_{G_n}|\mathcal{K}_K(t-s,x-y)|\,|F_n|\,dy\,ds\\
&\leq |G_m|^{1/p}
 \lVert\mathcal{K}_K\rVert_{L^\infty}
 |G_n|^{1/p}\lVert F_n\rVert_{L_{t,x}^{p'}}\\
&\leq (K^{r-12})^{1/p}
 K^{\frac52+\varepsilon+\frac\gamma4}
 \lVert F_n\rVert_{L_{t,x}^{p'}},
\end{align*}
where we applied (\ref{4.1}) as $2C_W+2<|t-s|<K^\gamma<K$. Then
\begin{align*}
&\lVert A^{(2)}\rVert_{\ell^2L_{t,x}^{p'}\to\ell^2L_{t,x}^p}
=\sup_{F\ne0}
 \frac{\left(\sum_m\left\lVert
 \sum_n A^{(2)}_{mn}F_n\right\rVert_{L_{t,x}^p}^2\right)^{1/2}}
      {\left(\sum_n\lVert F_n\rVert_{L_{t,x}^{p'}}^2\right)^{1/2}}\lesssim\sup_{F\ne0}
 \frac{K^{\frac rp-\frac{12}{p}+\frac52+\varepsilon+\frac\gamma4}
 \left[\sum_m\left(\sum_n
 \lVert F_n\rVert_{L_{t,x}^{p'}}\right)^2\right]^{1/2}}
      {\left(\sum_n\lVert F_n\rVert_{L_{t,x}^{p'}}^2\right)^{1/2}}\\
&\lesssim\sup_{F\ne0}
 \frac{K^{\frac{r-12}{p}+\frac52+\varepsilon+\frac\gamma4}
 \left[\sum_m K^\gamma
 \left(\sum_n\lVert F_n\rVert_{L_{t,x}^{p'}}^2\right)\right]^{1/2}}
      {\left(\sum_n\lVert F_n\rVert_{L_{t,x}^{p'}}^2\right)^{1/2}}\lesssim\sup_{F\ne0}
 \frac{K^{\frac{r-12}{p}+\frac52+\varepsilon+\frac\gamma4}
 \left[K^{2\gamma}
 \left(\sum_n\lVert F_n\rVert_{L_{t,x}^{p'}}^2\right)\right]^{1/2}}
      {\left(\sum_n\lVert F_n\rVert_{L_{t,x}^{p'}}^2\right)^{1/2}}\\
&=K^{\frac{r-12}{p}+\frac52+\varepsilon+\frac\gamma4+\gamma}=K^{4-\frac{12}{p}
 -(\frac32-\frac rp-\frac54\gamma-\varepsilon)}
\leq K^{4-\frac{12}{p}},
\end{align*}
where we used $\frac{5}{4}\gamma<\frac{3}{2}-\frac rp$ in (\ref{4.4}). Thus
\begin{align*}
\lVert A^{(2)}\rVert_{\ell^2L_{t,x}^{p'}\to\ell^2L_{t,x}^p}
\lesssim K^{4-\frac{12}{p}}. \label{4.10}\tag{4.10}
\end{align*}
Combining (\ref{4.9}) and (\ref{4.10}), we have shown (\ref{4.8}), which completes the proof.
\end{proof}

\section{Long-Time Strichartz Bounds: Control of Nonlinearity}
In order to close the bootstrap argument regarding (\ref{3.11}), we need the following result.
\begin{prop}
For small $\gamma>0$ (say $\gamma=10^{-7}$), suppose that $u$ be a solution to (\ref{2.1}) on $\R\times\T^4$ such that
\begin{align*}
 \sup_{t\in[0,T]}\lVert\mathcal D_N u(t)\rVert_{H^1}\leq\eta,
 \qquad\mbox{ with } T\leq N^\gamma. \label{5.1}\tag{5.1}
\end{align*}
For each dyadic $K$, define $A_K=A_K(T)$ as in (\ref{3.12}). If $A_K\lesssim1$ for any $K$, then
\begin{align*}
 A_K\lesssim\eta,
 \qquad\sum_{K\geq N}A_K^2\lesssim\eta^2. \label{5.2}\tag{5.2}
\end{align*}
\end{prop}
Before starting the proof, we first recall a "discrete acausal Gronwall inequality". For a proof see \cite[Theorem~1.19 and Corollary~1.20]{Tao06}.
\begin{lemma}[Discrete acausal Gronwall inequality]
Suppose $\eta\ll1$, and let $\{b_K\}$ and $\{c_K\}$ be two positive
sequences satisfying
\[
 \begin{cases}
 b_K\lesssim c_K+\eta\displaystyle\sum_M
 \min\left(\dfrac K M,\dfrac M K\right)^c b_M,\\[4pt]
 \displaystyle\sup_K\dfrac{b_K}{K^{c'}}<\infty,
 \end{cases}
\]
where $0<c'<c$ are constants. Then
\[
 b_K\lesssim\sup_M
 \min\left(\frac K M,\frac M K\right)^{c'}c_M
\]
uniformly for all $K$.
\end{lemma}

\begin{proof}[Proof of Proposition 5.1]
Throughout the proof, we fix $\gamma=10^{-7}$ and it turns out that this works. Let 
\[
 a_K\triangleq
 \begin{cases}
 K\lVert P_K\mathcal D_N  u(0)\rVert_{L^2},&K\geq N,\\
 C_0\eta,&K<N.
 \end{cases}
\]
We will first prove
\begin{equation}
 A_K\leq C a_K+C\eta^3K^{-\alpha}
 +C\eta\sum_M\min\left(\frac K M,\frac M K\right)^c A_M^2.
 \label{5.3}\tag{5.3}
\end{equation}
for any $K$.\par
Note that (\ref{5.1}) implies
$$\|\mathcal{D}_N u\|_{X^1(I)}\lesssim \eta$$
for any interval $I\subset [0,T]$ with $|I|\lesssim 1$. To bound $A_K$, we choose an interval $J\subset [0,T]$ with $|J|\lesssim K^\gamma$. Since $T\le N^\gamma$, if $K\ge N$, we just choose $J=[0,T]$; if $k<N$, by translation, we will also assume that the left endpoint of $J$ is 0. \par
Now we let $J=[0,T^\prime]$ with $T^\prime\le T\le N^\gamma$ and start with the evolution equation satisfied by $P_K\mathcal{D}_Nu$, namely,
$$(i\partial_t+\Delta_\beta)P_K\mathcal{D}_Nu=P_K\mathcal{D}_N(|u|^2u).$$
By Littlewood-Paley decomposition, we have
\begin{align*}
 (i\partial_t+\Delta_\beta)P_K\mathcal D_N u
 &=\sum_{K_1,K_2,K_3}P_K\mathcal D_N
 \bigl(P_{K_1}u\,\overline{P_{K_2}u}\,P_{K_3}u\bigr)\\
 &=\sum_{\substack{\text{at least two }K_j\gtrsim K}}
 P_K\mathcal D_N\bigl(P_{K_1}u\,\overline{P_{K_2}u}\,P_{K_3}u\bigr)\label{5.4}\tag{5.4}\\
 &=\sum_{j=1}^3\sum_{\substack{K_j\sim K\\ K_i\ll K\ (i\neq j)}}
 P_K\mathcal D_N\bigl(P_{K_1}u\,\overline{P_{K_2}u}\,P_{K_3}u\bigr).
 \label{5.5}\tag{5.5}
\end{align*}
Fix $\alpha_1=10^{-5}$. We further decompose (\ref{5.5}) as the sum of the following four contributions:
\begin{align*}
 (\ref{5.5})=&\left\{2\sum_{\substack{K_1\sim K\\
 K^{\alpha_1}\lesssim\max_{i\neq1}K_i\ll K}}
 P_K\mathcal D_N\bigl(P_{K_1}u\,\overline{P_{K_2}u}\,P_{K_3}u\bigr)\right.\\
 &\qquad\left.+\sum_{\substack{K_2\sim K\\
 K^{\alpha_1}\lesssim\max_{i\neq2}K_i\ll K}}
 P_K\mathcal D_N\bigl(P_{K_1}u\,\overline{P_{K_2}u}\,P_{K_3}u\bigr)\right\}\label{5.6}\tag{5.6}\\
 &+\sum_{\substack{K_2\sim K\\ \max_{i\neq2}K_i\ll K^{\alpha_1}}}
 P_K\mathcal D_N\bigl(P_{K_1}u\,\overline{P_{K_2}u}\,P_{K_3}u\bigr)\label{5.7}\tag{5.7}\\
 &+2\sum_{\substack{K_1\sim K\\ \max_{i\neq1}K_i\ll K^{\alpha_1}}}
 P_K\mathcal D_N\bigl(P_{K_1}u\,
 \mathbb P_{\neq0}(\overline{P_{K_2}u}\,P_{K_3}u)\bigr)
 \label{5.8}\tag{5.8}\\
 &+2P_K\mathcal D_N u\cdot \mathbb{P}_0\left(
 \sum_{K_2,K_3\ll K^{\alpha_1}}
 \overline{P_{K_2}u}\,P_{K_3}u\right).\label{5.9}
 \tag{5.9}
\end{align*}
We denote (\ref{5.4}) by $\mathcal{N}_1$, (\ref{5.6}) by $\mathcal N_2$, (\ref{5.7}) by $\mathcal N_3$, and (\ref{5.8}) by
$\mathcal N_4$, and set
\[
 \omega(t)\triangleq2\mathbb P_0\left(\sum_{K_2,K_3\ll K^{\alpha_1}}
 \overline{P_{K_2}u}\,P_{K_3}u\right).
 \]
Then
\[
 (i\partial_t+\Delta_\beta)P_K\mathcal D_N u
 =\mathcal N_1+\mathcal N_2+\mathcal N_3+\mathcal N_4
 +\omega(t)\cdot P_K\mathcal D_N u.
\]\par
Define
\[
 v(t)\triangleq e^{i\Omega(t)}P_K\mathcal D_N u(t),
 \qquad \Omega(t)\triangleq\int_0^t\omega(s)\,ds.
\]
Then
\[
 (i\partial_t+\Delta_\beta)v(t)
 =\mathcal N_1'+\mathcal N_2'+\mathcal N_3'+\mathcal N_4',
\]
where $\mathcal N_j'\triangleq e^{i\Omega(t)}\mathcal N_j$. By Duhamel's formula,
\[
 v(t)=e^{it\Delta_\beta}P_K\mathcal{D}_N u(0)
 -i\int_0^t e^{i(t-s)\Delta_\beta}
 \bigl(\mathcal N_1'(s)+\mathcal N_2'(s)
 +\mathcal N_3'(s)+\mathcal N_4'(s)\bigr)\,ds.
\]
For $0\leq t\leq T'$, write
\[
 v(t)=v_{\mathrm{lin}}(t)
 -i\sum_{0\leq m\leq T'}(v_m'+v_m'')(t),
\]
where $v_{\mathrm{lin}}(t)\triangleq e^{it\Delta}P_K\mathcal D_N u(0)$. Let
\[
 F'\triangleq\mathcal N_1'+\mathcal N_2'+\mathcal N_3'+\mathcal N_4'
 \triangleq e^{i\Omega(t)}F.
\]
Then we define
\[
 \begin{aligned}
 v_m'(t)&\triangleq\mathbf1_{[m,m+1)}(t)
 \int_m^t e^{i(t-s)\Delta_\beta}F'(s)\,ds
 \triangleq\mathbf1_{[m,m+1)}(t)\widetilde v_m(t),\\
 v_m''(t)&\triangleq\mathbf1_{[m+1,\infty)\cap J}(t)e^{it\Delta_\beta}g_m,
 \end{aligned}
\]
where
\[
 g_m(t)\triangleq\int_m^{m+1}e^{-is\Delta_\beta}
 \bigl(\mathcal N_1'(s)+\mathcal N_2'(s)
 +\mathcal N_3'(s)+\mathcal N_4'(s)\bigr)\,ds.
\]
By the long-time Strichartz estimate in Section~4 (i.e. Proposition 4.2) at $p=p_0$ and
$p=12$, together with interpolation on each unit time interval, we have
$$
\|v_{\mathrm{lin}}\|_{S_{K,J}}
\lesssim K\|P_K\mathcal D_Nu(0)\|_{L_x^2}
\lesssim a_K.
$$\par
It remains to estimate the Duhamel terms.
Denote by $v_m^{(j)'}$ and $v_m^{(j)''}$ the corresponding contributions
from $\mathcal N_j^\prime$. Thus
\[
 v_m'=\sum_{j=1}^4v_m^{(j)'},
 \qquad v_m''=\sum_{j=1}^4v_m^{(j)''}.
\]
Since $v_m'$ is nonzero only on the $m^{\mathrm{th}}$ time interval,
\begin{align*}
 \lVert v_m'\rVert_{S_{K,J}}
 &=\sup_{p_0\leq p\leq12}
 K^{\frac6p-1}\lVert\widetilde v_m\rVert_{L^p_{t,x}(I_m\times\mathbb T^4)}\lesssim K\lVert\widetilde v_m\rVert_{X^0(I_m)}
 =\lVert\widetilde v_m\rVert_{X^1(I_m)}, \label{5.10}\tag{5.10}
 \end{align*}
where we used (\ref{2.9}) in the inequality. On the other hand, we note that for any function $w$ we have
\[
 \begin{aligned}
 K^{\frac6p-1}\lVert w\rVert_{L^p}
 &\leq\left(K^{\frac6{p_0}-1}\lVert w\rVert_{L^{p_0}}\right)^\theta
 \left(K^{\frac6{12}-1}\lVert w\rVert_{L^{12}}\right)^{1-\theta}\leq\max\left(
 K^{\frac6{p_0}-1}\lVert w\rVert_{L^{p_0}},
 K^{\frac6{12}-1}\lVert w\rVert_{L^{12}}\right).
 \end{aligned}
\]
Since $a\leq\max(b,c)$ implies $a^2\leq b^2+c^2$, we obtain
\[
 \begin{aligned}
 \sum_n\left[
 K^{\frac6p-1}\lVert e^{it\Delta_\beta}g_m\rVert_{L^p_{t,x}(I_n\times\mathbb T^4)}
 \right]^2\leq&\sum_n\left[
 K^{\frac6{p_0}-1}\lVert e^{it\Delta_\beta}g_m\rVert_{L^{p_0}_{t,x}}\right]^2
 +\sum_n\left[
 K^{\frac6{12}-1}\lVert e^{it\Delta_\beta}g_m\rVert_{L^{12}_{t,x}}\right]^2\\
 \lesssim &\,K^2\lVert g_m\rVert_{L^2}^2,
 \end{aligned}
\]
where we used Proposition 4.2 in the last inequality. Therefore, we obtain
\begin{align*}
 \lVert v_m''\rVert_{S_{K,J}}\lesssim\lVert e^{it\Delta_\beta}g_m\rVert_{S_{K,J}}
 \lesssim K\lVert g_m\rVert_{L^2}. \label{5.11}\tag{5.11}
\end{align*}
Next, in terms of (\ref{5.10}), we use (\ref{2.10}) to get
\[
 \begin{aligned}
 \lVert v_m'\rVert_{S_{K,J}}
 &\lesssim\lVert\widetilde v_m\rVert_{X^1(I_m)}\lesssim K\sup_{\lVert\psi\rVert_{Y^0(I_m)}\leq1}
 \left|\int_{I_m\times\mathbb T^4}
 e^{i\Omega(t)}F(t,x)\overline{\psi(t,x)}\,dx\,dt\right|.
 \end{aligned}
\]
On the other hand, in terms of (\ref{5.11}), we have the following
\[
 \begin{aligned}
 \lVert g_m\rVert_{L^2}
 &=\sup_{\lVert\phi\rVert_{L^2}\leq1}
 \bigl|\langle g_m,\phi\rangle_{L_x^2}\bigr|=\sup_{\lVert\phi\rVert_{L^2}\leq1}
 \left|\int_a^b
 \left\langle e^{it\Delta_\beta}e^{i\Omega(t)}F(t),\phi\right\rangle_{L_x^2}
 \,dt\right|\\
 &=\sup_{\lVert\phi\rVert_{L^2}\leq1}
 \left|\int_{I_m\times\mathbb T^4}
 e^{i\Omega(t)}F(t,x)\overline{e^{it\Delta_\beta}\phi(x)}\,dx\,dt
 \right|\le\sup_{\lVert\psi\rVert_{Y^0(I_m)}\leq1}
 \left|\int_{I_m\times\mathbb T^4}
 e^{i\Omega(t)}F(t,x)\overline{\psi(x)}\,dx\,dt\right|,
 \end{aligned}
\]
where we used the fact that if $\psi=e^{it\Delta_\beta}\phi$, then 
$$\lVert\phi\rVert_{L^2}\leq1
 \quad\Longleftrightarrow\quad
 \lVert\psi\rVert_{Y^0(I_m)}\leq1.$$
Moreover, if $F=P_K\mathcal D_N(f_1f_2f_3)$, then
\[
 \left|\int e^{i\Omega(t)}P_K\mathcal D_N(f_1f_2f_3)
 \overline{\psi(x)}\,dx\,dt\right|
 \leq\int|f_1f_2f_3P_K\mathcal D_N\psi|\,dx\,dt.
\]
Therefore, for each $m$ and $j=1,2,3,4$,
\begin{align*}
 \lVert v_m^{(j)'}\rVert_{S_{K,J}}+\lVert v_m^{(j)''}\rVert_{S_{K,J}}
 &\lesssim K\sup_{\lVert\psi\rVert_{Y^0(I_m)}\leq1}
 \left|\int_{I_m\times\mathbb T^4}
 e^{i\Omega(t)}F(t,x)\overline{\psi(x)}\,dx\,dt\right|\\
 &\lesssim K\int_{I_m\times\mathbb T^4}
 |f_1f_2f_3(P_K\mathcal D_N\psi)|\,dx\,dt,\label{5.12}\tag{5.12}
\end{align*}
where $\lVert\psi\rVert_{Y^0(I_m)}\leq1$.\par
We now estimate the terms $\mathcal{N}_1^\prime,\ldots,\mathcal{N}_4^\prime$ in turn.\par
\underline{(1). The term $\mathcal{N}_1^\prime$.}\par
Suppose that
$K_1\geq K_2\geq K_3$ and $K\lesssim K_2$. Then, we must have $K_1\sim K_2$. \par
By Lemma 3.1 (5) above and the definitions of $X^s$ and $Y^s$, we have the following controls:
 \begin{align*}
 \lVert P_{K_1}u\rVert_{L^{60/11}_{t,x}}
 &\lesssim \theta_N(K_1)^{-1}\lVert P_{K_1}\mathcal D_N  u\rVert_{L^{60/11}_{t,x}}\lesssim \theta_N(K_1)^{-1}K_1^{-\frac1{10}}B_{K_1,I_m},\label{5.13}\tag{5.13}\\[3pt]
 \lVert P_{K_3}u\rVert_{L^{180/29}_{t,x}}
 &\lesssim \theta_N(K_3)^{-1}\lVert P_{K_3}\mathcal D_N  u\rVert_{L^{180/29}_{t,x}}\lesssim\theta_N(K_3)^{-1}K_3^{\frac1{30}}B_{K_3,I_m},\label{5.14}\tag{5.14}
 \end{align*}
where $B_{K_1,I_m}$ and $B_{K_3,I_m}$ are defined as in (\ref{3.11}). Since $\frac{180}{59}>3$, we also have
 \begin{align*}
 \lVert P_{K_2}u\rVert_{L^{180/59}_{t,x}}
 &\lesssim K_2^{2-\frac6{180/59}}\lVert P_{K_2}u\rVert_{Y^0(I_m)}=K_2^{1-\frac6{180/59}}\theta_N(K_2)^{-1}
 \bigl[K_2\theta_N(K_2)\lVert P_{K_2}u\rVert_{Y^0(I_m)}\bigr]\\
 &\lesssim\eta K_2^{-\frac{29}{30}}\theta_N(K_2)^{-1},\label{5.15}\tag{5.15}
 \end{align*}
where the bracket is bounded by
$\lVert\mathcal D_N  u\rVert_{X^1(I)}\lesssim\eta$. Moreover, we note that
\begin{align*}
 \lVert P_K\mathcal D_N \psi\rVert_{L^{180/59}_{t,x}}
 &\lesssim K^{2-\frac6{180/29}}
 \lVert P_K\mathcal D_N \psi\rVert_{Y^0(I)}\lesssim K^{2-\frac6{180/59}}\theta_N(K)\lVert\psi\rVert_{Y^0}
 =K^{\frac1{30}}\theta_N(K). \label{5.16}\tag{5.16}
\end{align*}\par
Now, note that
$$\frac1{\sfrac{60}{11}}+\frac2{\sfrac{180}{59}}+\frac1{\sfrac{180}{29}}=1.$$
Then, H\"older's inequality and (\ref{5.13})-(\ref{5.16}) give
\begin{align*}
(\ref{5.12})&\lesssim K\lVert P_{K_1}u\rVert_{L^{60/11}_{t,x}}
 \lVert P_{K_2}u\rVert_{L^{180/59}_{t,x}}
 \lVert P_{K_3}u\rVert_{L^{180/29}_{t,x}}
 \lVert P_K\mathcal D_N \psi\rVert_{L^{180/59}_{t,x}}\\
&\lesssim \eta K\,
 \frac1{\theta_N(K_1)}\frac1{\theta_N(K_3)}\frac{\theta_N(K)}{\theta_N(K_2)}
 \frac{K_3^{1/30}K^{1/30}}{K_1^{1/10}K_2^{29/30}}
 B_{K_1,I_m}B_{K_3,I_m}\\
 &\lesssim \eta K\,
 \frac{K_3^{1/30}}{K_1^{1/10}K_2^{28/30}}
 B_{K_1,I_m}B_{K_3,I_m}\lesssim \eta\frac{K^{2/30}K_3^{1/30}}{K_1^{1/10}}
 \bigl(B_{K_1,I}^{2}+B_{K_3,I}^{2}\bigr).\label{5.17}\tag{5.17}
\end{align*}
Summing (\ref{5.17}) over the dyadic frequencies $K_1$, $K_2$, and $K_3$ (note that $K_1\sim K_2$), we obtain
\begin{align*}
&\sum_{\substack{K_1,K_2,K_3}}(\ref{5.17})
\sim\sum_{\substack{K_1, K_3\\K_1\gtrsim K, K_1\geq K_3}}(\ref{5.17})\\[4pt]
\lesssim&\eta\sum_{\substack{K_1\\K_1\gtrsim K}}\sum_{\substack{K_3\\K_3\lesssim K_1}}
 \frac{K^{2/30}K_3^{1/30}}{K_1^{1/10}}B_{K_1,I_m}^{2}+\eta\sum_{K_3}\sum_{\substack{K_1\\K_1\geq K_3,K_1\gtrsim K}}
 \frac{K^{2/30}K_3^{1/30}}{K_1^{1/10}}B_{K_3,I_m}^{2}\\
\lesssim&\eta\sum_{\substack{K_1\\K_1\gtrsim K}}\left(\frac K{K_1}\right)^{2/30}B_{K_1,I_m}^{2}
 +\eta\sum_{\substack{K_3\\K_3\leq K}}\left(\frac{K_3}K\right)^{1/30}B_{K_3,I_m}^{2}+\eta\sum_{\substack{K_3\\K_3>K}}\left(\frac K{K_3}\right)^{2/30}B_{K_3,I_m}^{2}\\
\lesssim&\eta\sum_R\min\left\{\left(\frac RK\right)^{1/30},
 \left(\frac KR\right)^{1/30}\right\}B_{R,I_m}^{2}.
\end{align*}
Covering $J$ by $O(\max\{1,(K/R)^\gamma\})$ intervals of length at most
$R^\gamma$, we obtain
$$
\sum_{m:I_m\cap J\ne\emptyset} B_{R,I_m\cap J}^2
\lesssim \max\{1,(K/R)^\gamma\}\,A_R(T)^2
$$
whenever $|J|\le K^\gamma$.
Summing over $m$, we conclude
\begin{align*}
A_K(T)\lesssim
\left\lVert\sum_m\bigl(v_m^{(1)\prime}+v_m^{(1)\prime\prime}\bigr)
\right\rVert_{S_{K,J}}
\lesssim\eta\sum_R\min\left\{
\left(\frac RK\right)^{1/30-\gamma},
\left(\frac KR\right)^{1/30-\gamma}\right\}A_R(T)^2.\label{5.18}\tag{5.18}
\end{align*}\par
\underline{(2). The term $\mathcal{N}_2^\prime$.}\par
Suppose $K_1\geq K_2\geq K_3$, $K_1\sim K$, and
$K^{\alpha_1}\lesssim K_2\ll K$.
In this case, we will use the following two extra controls for (\ref{5.12}).

\noindent (a) We have
\begin{align*}
(\ref{5.12})&\lesssim K\lVert P_{K_3}u\,P_K\mathcal D_N \psi\rVert_{L^2_{t,x}}
 \lVert P_{K_2}u\,P_{K_1}u\rVert_{L^2_{t,x}}\\
&\lesssim KK_3K_2
 \left(\frac{K_3}K+\frac1{K_3}\right)^\frac{1}{8}
 \left(\frac{K_2}{K_1}+\frac1{K_2}\right)^\frac{1}{8}
 \lVert P_{K_3}u\rVert_{Y^0}
 \lVert P_K\mathcal D_N \psi\rVert_{Y^0}
 \lVert P_{K_2}u\rVert_{Y^0}
 \lVert P_{K_1}u\rVert_{Y^0}.\\
 &\lesssim\eta^3
 \left(\frac{K_3}K+\frac1{K_3}\right)^\frac{1}{8}
 \left(\frac{K_2}K+\frac1{K_2}\right)^\frac{1}{8},\label{5.19}\tag{5.19}
\end{align*}
where we used $K\sim K_1$ and
\[
\begin{cases}
\lVert P_{K_i}u\rVert_{Y^0}\lesssim
 \eta K_i^{-1}\theta_N(K_i)^{-1},&i=1,2,3.\\
\lVert P_K\mathcal D_N\psi\rVert_{Y^0}\lesssim
 \theta_N(K)\lVert\psi\rVert_{Y^0}\lesssim \theta_N(K).
\end{cases}
\]

\noindent (b) Recall that $\displaystyle{a=\frac{1}{100}}$ and $\displaystyle{p_0=\frac6{2-a}}$. We pick $\displaystyle{p_*=\frac{2p_0}{p_0-2}=\frac6{1+a}}$. Then $2/p_0+2/p_*=1$. Also,
\begin{align*}
\lVert P_K\mathcal D_N\psi\rVert_{L^{p_0}_{t,x}}
&\lesssim K^{2-6/p_0}\lVert P_K\mathcal D_N\psi\rVert_{Y^0}
 \lesssim K^{2-6/p_0}\theta_N(K)\lVert\psi\rVert_{Y^0}
 =K^a \theta_N(K),\\
\lVert P_{K_1}u\rVert_{L^{p_0}_{t,x}}
&\lesssim \theta_N(K_1)^{-1}\lVert P_{K_1}\mathcal D _Nu\rVert_{L^{p_0}_{t,x}}
 \lesssim \theta_N(K_1)^{-1}K_1^{1-6/p_0}B_{K_1,I_m}
 =\theta_N(K_1)^{-1}K_1^{a-1}B_{K_1,I_m},\\
\lVert P_{K_2}u\rVert_{L^{p_*}_{t,x}}
&\lesssim \theta_N(K_2)^{-1}\lVert P_{K_2}\mathcal D _Nu\rVert_{L^{p_*}_{t,x}}
 \lesssim \theta_N(K_2)^{-1}K_2^{1-6/p_*}B_{K_2,I_m}
 \lesssim K_2^{-a}B_{K_2,I_m},\\
\lVert P_{K_3}u\rVert_{L^{p_*}_{t,x}}
&\lesssim\cdots\lesssim K_3^{-a}B_{K_3,I_m}.
\end{align*}
Therefore, H\"older inequality gives
\begin{align*}
(\ref{5.12})&\lesssim K\lVert P_{K_1}u\rVert_{L^{p_0}_{t,x}}
 \lVert P_{K_2}u\rVert_{L^{p_*}_{t,x}}
 \lVert P_{K_3}u\rVert_{L^{p_*}_{t,x}}
 \lVert P_K\mathcal D_N\psi\rVert_{L^{p_0}_{t,x}}\\
&\lesssim\left(\frac{K^2}{K_2K_3}\right)^a
 B_{K_1,I_m}B_{K_2,I_m}B_{K_3,I_m}.\label{5.20}\tag{5.20}
\end{align*}\par
Now we pick $\displaystyle{\delta=\frac{1}{100}}$ and further decompose
\[
\mathcal N'_2
=\sum_{\substack{K_1\sim K\\
 \text{at least one of }K_2,K_3\in[K^{\alpha_1},K^{1-\delta}]}}
+\sum_{\substack{K_1\sim K\\K_2>K^{1-\delta}\\K_3<K^{\alpha_1}}}
+\sum_{\substack{K_1\sim K\\K^{1-\delta}<K_3\leq K_2\ll K}}
\triangleq\mathcal N'_{21}+\mathcal N'_{22}+\mathcal N'_{23}.
\]
Similarly, we also decompose $v_m^{(2)\prime}=v_m^{(21)\prime}+v_m^{(22)\prime}+v_m^{(23)\prime}$ and $v_m^{(2)\prime\prime}=v_m^{(21)\prime\prime}+v_m^{(22)\prime\prime}+v_m^{(23)\prime\prime}$.\par
\underline{(2.1). The term $\mathcal{N}_{21}^\prime$.}\par
In this case, without loss of generality, we assume $K^{\alpha_1}\leq K_2\leq K^{1-\delta}$, where
$\delta=1/100>\alpha_1$. Then
\[
\frac{K_2}K+\frac1{K_2}\leq K^{-\delta}+K^{-\alpha_1}
 \leq 2K^{-\alpha_1},
\]
which by (\ref{5.19}) implies
\[
(\ref{5.12})\lesssim\eta^3\times1\times K^{-\frac{1}{8}\alpha_1}.
\]
Consequently,
\begin{align*}
A_K(T)&\lesssim\left\lVert\sum_m\bigl(v_m^{(21)\prime}+v_m^{(21)\prime\prime}\bigr)
\right\rVert_{S_{K,J}}
\lesssim(1+K^\gamma)\sup_m
\lVert v_m^{(21)\prime}+v_m^{(21)\prime\prime}\rVert_{S_{K,J}}\\
&\lesssim(1+K^\gamma)\sum_{K_2,K_3}\eta^3K^{-\frac{1}{8}\alpha_1}\lesssim(1+K^\gamma)\eta^3K^{-\frac{1}{8}\alpha_1}(1+\log K)^2\lesssim\eta^3K^{-\frac{1}{8}\alpha_1/2},\label{5.21}\tag{5.21}
\end{align*}
where we used $\gamma<\frac{1/8\cdot\alpha_1}{16}$ in the last inequality.\par
\underline{(2.2). The term $\mathcal{N}_{22}^\prime$.}\par
We still use (\ref{5.17}) to get
\begin{align*}
(\ref{5.12})&\lesssim\eta K\,
 \frac1{\theta_N(K_1)}\frac1{\theta_N(K_3)}\frac{\theta_N(K)}{\theta_N(K_2)}
 \frac{K_3^{1/30}K^{1/30}}{K_1^{1/10}K_2^{29/30}}
 B_{K_1,I_m}B_{K_3,I_m}\\
&\lesssim\eta K\cdot 1\cdot \frac{K_3^{1/30}}{K^{1/15}K_2^{29/30}}
 B_{K_1,I_m}B_{K_3,I_m}\lesssim\eta\frac{K_3^{1/30}K^{14/15}}{K_2^{29/30}}
 B_{K_1,I_m}B_{K_3,I_m}
 \lesssim\eta^3\frac{K_3^{1/30}K^{14/15}}{K_2^{29/30}},
\end{align*}
where in the last step we used the fact that for every $p_0\leq p\leq12$ and for every $R$,
\[
R^{6/p-1}\lVert P_R\mathcal D_N u\rVert_{L^p_{t,x}}
 \lesssim R\lVert P_R\mathcal D_N u\rVert_{X^0(I_m)}
 \lesssim\lVert\mathcal D_N u\rVert_{X^1(I_m)}\lesssim\eta.
\]
Therefore,
\begin{align*}
A_K(T)&\lesssim\lVert v_m^{(22)\prime}+v_m^{(22)\prime\prime}\rVert_{S_{K,J}}
\lesssim\sum_{K_2,K_3}\eta^3
 \frac{K_3^{1/30}K^{14/15}}{K_2^{29/30}}=\eta^3K^{14/15}
 \sum_{\substack{K_2\\K^{1-\delta}<K_2\ll K}}\frac1{K_2^{29/30}}
 \sum_{\substack{K_3\\K_3<K^{\alpha_1}}}K_3^{1/30}\\
&\lesssim\eta^3K^{14/15}K^{-\frac{29}{30}(1-\delta)}K^{\alpha_1/30}
 =\eta^3K^{(-1+29\delta+\alpha_1)/30}.
\end{align*}
Denote
\[
a_{22}=\frac{1-\alpha_1-29\delta}{30}>0.
\]
Then
\begin{align*}
A_K(T)\lesssim\left\lVert\sum_m\bigl(v_m^{(22)\prime}+v_m^{(22)\prime\prime}\bigr)
\right\rVert_{S_{K,J}}
\lesssim\eta^3K^{-a_{22}}(1+K^\gamma)
\lesssim\eta^3K^{-a_{22}+\gamma}.\label{5.22}\tag{5.22}
\end{align*}
where by our choice of $\gamma$, it's easy to see that $a_{22}-\gamma>0$.\par
\underline{(2.3). The term $\mathcal{N}_{23}^\prime$.}\par
In this case, we have $K^{1-\delta}<K_3\leq K_2\ll K$, so
$1/K_3\lesssim K_3/K$ and $1/K_2\lesssim K_2/K$.
Applying (\ref{5.19}), we obtain
\[
(\ref{5.12})\lesssim\eta^3\left(\frac{K_2K_3}{K^2}\right)^\frac{1}{8}.
\]
Interpolating this with (\ref{5.20}), we get
\begin{align*}
(\ref{5.12})&\lesssim
 \left[\eta^3\left(\frac{K_2K_3}{K^2}\right)^{1/8}\right]^{1/3}
 \left[\left(\frac{K^2}{K_2K_3}\right)^a
 B_{K_1,I_m}B_{K_2,I_m}B_{K_3,I_m}\right]^{2/3}\\
&=\eta\left(\frac{K_2K_3}{K^2}\right)^{(1/8-2a)/3}
 \bigl(B_{K_1,I_m}B_{K_2,I_m}B_{K_3,I_m}\bigr)^{2/3}.
\end{align*}
Then we sum over $m$ 
\begin{align*}
\sum_m(\ref{5.12})&\lesssim\eta\left(\frac{K_2K_3}{K^2}\right)^{(1/8-2a)/3}
 \left(\sum_m B_{K_1,I_m}^{2}\right)^{1/3}
 \left(\sum_m B_{K_2,I_m}^{2}\right)^{1/3}
 \left(\sum_m B_{K_3,I_m}^{2}\right)^{1/3}\\
 &\lesssim\eta\left(\frac{K_2K_3}{K^2}\right)^{(1/8-2a)/3}
 A_{K_1}^{2/3}\cdot\left(\frac{K}{K_2}\right)^{\gamma/3}A_{K_2}^{2/3}\cdot\left(\frac{K}{K_3}\right)^{\gamma/3}A_{K_3}^{2/3}.\\
&\lesssim\eta\left(\frac{K_2K_3}{K^2}\right)^{(1/8-2a-\gamma)/3}
 A_{K_1}^{2/3}A_{K_2}^{2/3}A_{K_3}^{2/3}\lesssim\eta\left(\frac{K_2K_3}{K^2}\right)^{(1/8-2a-\gamma)/3}(A_{K_1}^{2}+A_{K_2}^{2}+A_{K_3}^{2}),
\end{align*}
where we used H\"older inequality in the first step and AM-GM inequality in the last step.
Therefore,
\begin{align*}
\sum_{\substack{K_1,K_2,K_3\\K_2\ll K,\ K_3\leq K_2\\K_1\sim K}}\sum_m(\ref{5.12})
&\lesssim\eta\left(\sum_{\substack{K_2\\K_2\ll K}}\left(\frac{K_2}K\right)^{(1/8-2a-\gamma)/3}
 \sum_{\substack{K_3\\K_3\leq K_2}}\left(\frac{K_3}K\right)^{(1/8-2a-\gamma)/3}\right)
 \sum_{K_1\sim K}A_{K_1}^{2}\\
&\quad+\eta\sum_{K_2}\left(\frac{K_2}K\right)^{(1/8-2a-\gamma)/3}
 \left(\sum_{\substack{K_3\\K_3\leq K_2}}\left(\frac{K_3}K\right)^{(1/8-2a-\gamma)/3}\right)A_{K_2}^{2}\\
&\quad+\eta\sum_{K_3}\left(\frac{K_3}K\right)^{(1/8-2a-\gamma)/3}
 \left(\sum_{\substack{K_2\\K_3\leq K_2\ll K}}\left(\frac{K_2}K\right)^{(1/8-2a-\gamma)/3}\right)A_{K_3}^{2}.\\
\lesssim&\,\eta\sum_{K_1\sim K}A_{K_1}^{2}
+\eta\sum_{K_2}\left(\frac{K_2}K\right)^{(1/4-4a-2\gamma)/3}A_{K_2}^{2}
+\eta\sum_{K_3}\left(\frac{K_3}K\right)^{(1/8-2a-\gamma)/3}A_{K_3}^{2}.
\end{align*}
Thus, we obtain
\begin{align*}
A_K(T)\lesssim\eta\left[
 \sum_{K_1\sim K}A_{K_1}^{2}
 +\sum_{R\ll K}\left(\frac RK\right)^{(1/8-2a-\gamma)/3}A_R^{2}\right].\label{5.23}\tag{5.23}
\end{align*}\par
\underline{(3). The terms $\mathcal{N}_{3}^\prime$ and $\mathcal{N}_{4}^\prime$.}\par
Recall that
\begin{align*}
\mathcal N'_3&=e^{i\Omega(t)}\sum_{K_2\sim K}
 P_K\mathcal D_N\left(\overline{P_{K_2}u}
 \sum_{\substack{K_1,K_3\\\max(K_1,K_3)\ll K^{\alpha_1}}}P_{K_1}u\,P_{K_3}u\right),\\
\mathcal N'_4&=e^{i\Omega(t)}P_K\mathcal D_N\left(
 P_{K_1}u\,\mathbb P_{\neq0}\bigl(\overline{P_{K_2}u}\,P_{K_3}u\bigr)\right).
\end{align*}
For convenience, let $R_0$ denote the dyadic cutoff such that
$R\ll K^\alpha$ if and only if $R<R_0$. Moreover, we define
\[
\rho(t,x)=\begin{cases}
\displaystyle\rho_3(t,x)=\sum_{K_1,K_3<R_0}P_{K_1}u\,P_{K_3}u
 =(P_{<R_0}u)^2,&\text{for }\mathcal N'_3,\\[5pt]
\displaystyle\rho_4(t,x)=2\mathbb P_{\neq0}\left(\sum_{K_2,K_3<R_0}
 \overline{P_{K_2}u}\,P_{K_3}u\right)
 =2\mathbb P_{\neq0}\bigl(\overline{P_{<R_0}u}\,P_{<R_0}u\bigr),
 &\text{for }\mathcal N'_4.
\end{cases}
\]
Then
\begin{align*}
\mathcal N'_3&=e^{i\Omega(t)}\sum_{K_2\sim K}
 P_K\mathcal D_N \bigl(\overline{P_{K_2}u}\,\rho_3\bigr)
 \sim e^{i\Omega(t)}P_K\mathcal D_N \bigl(\overline{P_{K_2}u}\,\rho_3\bigr),
 \quad K_2\sim K,\\
\mathcal N'_4&=e^{i\Omega(t)}P_K\mathcal D_N \bigl(P_{K_1}u\,\rho_4\bigr).
\end{align*}
From now on, we use $f(t,x)$ to represent either $\overline{P_{K_2}u}$ or $P_{K_1}u$,
where $K_2\sim K$ or $K_1\sim K$. To be more specific, We may also write $f^-=\overline{P_{K_2}u}$ and $f^+=P_{K_1}u$ later on. In addition, we use $H$ to represent $K_1$ or $K_2$
satisfying $K_1\sim K$ or $K_2\sim K$.
Let $\chi(t)=\chi_0(t-m)$ be a suitable time cutoff on this time interval $I_m$, and set
\[
h(t,x)=\chi(t)e^{i\Omega(t)}\rho(t,x).
\]
In this part, we need to study, on $t\in[m,m+1]$,
\begin{align*}
P_K\mathcal D_N \bigl(e^{i\Omega(t)}\rho(t,x)f(t,x)\bigr)
&=P_K\mathcal D_N \bigl(h(t,x)f(t,x)\bigr)=\sum_\ell\int c(\ell,\xi)
 P_K\mathcal D_N \bigl(e^{i(\ell\cdot x+\xi t)}f(t,x)\bigr)\,d\xi.\label{5.24}\tag{5.24}
\end{align*}\par
\underline{Step 1. Prove}
\begin{align*}
\underline{\sum_\ell\int_{\mathbb R}\langle\xi\rangle^{1/3}|c(\ell,\xi)|\,d\xi
\lesssim C\eta^2K^{4\alpha_1}(1+\log K)^{1/2}.}\label{5.25}\tag{5.25}
\end{align*}
Recall that
\[
\lVert\mathcal D_N  u\rVert_{X^1}+\lVert u\rVert_{X^1}\lesssim\eta,
\qquad
\lVert u\rVert_{L_t^\infty H_x^1}
+\lVert u\rVert_{L_t^\infty L_x^4}
+\lVert u\rVert_{L_{t,x}^6}\lesssim\eta,
\]
and denote that $\rho_3=V^2$ and $\rho_4=2\mathbb P_{\neq0}(|V|^2)$.
To prove (\ref{5.25}), we first see that
\begin{align*}
\lVert\chi\rho\rVert_{H_t^1H_x^2}\lesssim\eta^2R_0^4.\label{5.26}\tag{5.26}
\end{align*}
This is because:

\noindent (i) For $V_1,V_2=V$ or $\overline V$, we have
\[
\lVert\rho\rVert_{L_{t,x}^2}
\lesssim\lVert V_1\rVert_{L_t^2L_x^4}\lVert V_2\rVert_{L_t^\infty L_x^4}
\lesssim\eta^2,
\]
which implies
\[
\lVert\rho\rVert_{L_t^2H_x^2}\lesssim\eta^2R_0^2.
\]
\noindent (ii) Note that
\[
\partial_tV=i\Delta_\beta V-iP_{<R_0}(|u|^2u).
\]
Then we have the following two controls
\begin{align*}
\lVert(\Delta_\beta V_1)V_2\rVert_{L_{t,x}^2}
&\lesssim\lVert\Delta_\beta V_1\rVert_{L_t^2L_x^4}
 \lVert V_2\rVert_{L_t^\infty L_x^4}
 \lesssim R_0^2\eta^2,\\
\lVert P_{<R_0}(|u|^2u)V_2\rVert_{L_{t,x}^2}
&\lesssim\lVert\Delta_\beta V_1\rVert_{L_t^2L_x^4}
 \lVert V_2\rVert_{L_t^\infty L_x^4}\\
&\lesssim R_0\lVert |u|^2u\rVert_{L_{t,x}^2}\eta
 =R_0\eta\lVert u\rVert_{L_{t,x}^6}^{3}
 \lesssim R_0^2\eta^4<R_0^2\eta^2.
\end{align*}
Hence
\[
\lVert\partial_t\rho\rVert_{L_{t,x}^2}\lesssim R_0^2\eta^2,
\qquad
\lVert\partial_t\rho\rVert_{L_t^2H_x^2}\lesssim R_0^4\eta^2,
\]
which gives (\ref{5.26}). Next, we note that
\[
|\partial_t e^{i\Omega(t)}|
=|i\omega(t)e^{i\Omega(t)}|=|\omega(t)|
=2\lVert V(t)\rVert_{L_x^2}^{2}
\lesssim\lVert u(t)\rVert_{H^1}^{2}\lesssim\eta^2,
\]
which implies $\lVert h\rVert_{H_t^1H_x^2}\lesssim\eta^2R_0^4$.
Finally, we can control the left hand side of (\ref{5.25}) as follows:
\begin{align*}
\sum_\ell\int_{\mathbb R}\langle\xi\rangle^{1/3}|c(\ell,\xi)|\,d\xi
&\leq
 \left(\sum_{|\ell|\leq CR_0}\langle\ell\rangle^{-4}
 \int_{\mathbb R}\langle\xi\rangle^{-4/3}\,d\xi\right)^{1/2}
 \left(\sum_\ell\int_{\mathbb R}\langle\ell\rangle^4
 \langle\xi\rangle^2|c(\ell,\xi)|^2\,d\xi\right)^{1/2}\\
&\lesssim\left(\sum_{|\ell|\leq CR_0}\langle\ell\rangle^{-4}\right)^{1/2}
 \lVert h\rVert_{H_t^1H_x^2}\lesssim\eta^2R_0^4(1+\log R_0)^{1/2}\lesssim\eta^2K^{4\alpha_1}(1+\log K)^{1/2}.
\end{align*}
This proves (\ref{5.25}).\par
\underline{Step 2.}\par
By Step 1, we essentially only need to focus on expressions of the form
\[
\langle\xi\rangle^{-1/3}\chi_0(t-m)
\int_m^t e^{i(t-s)\Delta_\beta}P_K\mathcal D_N 
 \bigl(e^{i(\ell\cdot x+\xi s)}f(s,x)\bigr)\,ds.
\]
Therefore, denote
\begin{align*}
v'_{m,\ell,\xi}(t)
&=\mathbf1_{[m,m+1)}(t)\int_m^t e^{i(t-s)\Delta_\beta}
 P_K\mathcal D_N \bigl(e^{i(\ell\cdot x+\xi s)}f(s,x)\bigr)\,ds=\mathbf1_{[m,m+1)}(t)\int_m^t e^{i(t-s)\Delta}
 F^{\pm}_{\ell,\xi}(s,x)\,ds,\\
g_m&=\int_m^{m+1}e^{-is\Delta_\beta}P_K\mathcal D_N 
 \bigl(e^{i(\ell\cdot x+\xi s)}f(s,x)\bigr)\,ds,\\
v''_{m,\ell,\xi}&=\mathbf1_{[m+1,\infty)\cap J}=\,e^{it\Delta}g_m\,\left(=\mathbf1_{[m+1,\infty)\cap J}\,v'_{m,\ell,\xi}(\sigma)\right).
\end{align*}
We need to control
\[
\lVert v'_{m,\ell,\xi}\rVert_{X^{1,3/4}}
\quad\text{and}\quad
K\lVert v''_{m,\ell,\xi}(m+1)\rVert_{L^2}.
\]
Since
\begin{align*}
K\lVert v''_{m,\ell,\xi}(m+1)\rVert_{L^2}
\lesssim\lVert v'_{m,\ell,\xi}\rVert_{X^{1,3/4}},\label{5.27}\tag{5.27}
\end{align*}
we only need to focus on the latter norm $\lVert v'_{m,\ell,\xi}\rVert_{X^{1,3/4}}$.\par
In fact, by (\ref{2.11}), we have
\begin{align*}
\lVert v'_{m,\ell,\xi}\rVert_{X^{1,3/4}}
\lesssim\lVert F^{\pm}_{\ell,\xi}\rVert_{X^{1,-1/4}},\label{5.28}\tag{5.28}
\end{align*}
where
\begin{equation}
\begin{aligned}
\lVert F^{\pm}_{\ell,\xi}\rVert_{X^{1,-1/4}}^2
&=\sum_n\int_{\mathbb R}
 \langle n+\ell\rangle^2|P_K(n+\ell)|^2\theta_N(n+\ell)^2
 \,\langle\pm\zeta+\xi+Q_\beta(n+\ell)\rangle^{-1/2}
 |\widetilde {f^\pm}(n,\zeta)|^2\,d\zeta\\
&\lesssim\sum_n\int_{\mathbb R}\langle n\rangle^2\theta_N(n)^2
 |\widetilde {f^\pm}(n,\zeta)|^2\,d\zeta
 =\lVert\mathcal D_N  f\rVert_{L_t^2H_x^1}^2\lesssim\eta^2,
\end{aligned}\label{5.29}\tag{5.29}
\end{equation}
where we write $\widetilde {f^\pm}$ for the time--space Fourier transform of $f^\pm$, denote $\mu_{\mathrm{out}}\triangleq\pm\zeta+\xi+Q_\beta(n+\ell)$ and we directly used the rough control
$$\langle\mu_{\mathrm{out}}\rangle^{-1/2}\lesssim 1.$$
Furthermore, we denote
$\mu_{\mathrm{in}}\triangleq\zeta+Q_\beta(n)$. Then we have the following fact:\par
\begin{align*}
\mbox{If either }|\mu_{\mathrm{out}}|\gtrsim\Lambda \mbox{ or }
|\mu_{\mathrm{in}}|\gtrsim\Lambda,\qquad\mbox{ then }
\lVert F^{\pm}_{\ell,\xi}\rVert_{X^{1,-1/4}}
\lesssim\eta\Lambda^{-1/6}.\label{5.30}\tag{5.30}
\end{align*}
To see this, first if $|\mu_{\mathrm{out}}|\gtrsim\Lambda$, then
\begin{align*}
\lVert F^{\pm}_{\ell,\xi}\rVert_{X^{1,-1/4}}^2
&\lesssim\sum_n\int_{\mathbb R}\langle n\rangle^2\theta_N(n)^2
 \Lambda^{-1/2}|\widetilde {f^\pm}(n,\zeta)|^2\,d\zeta=\Lambda^{-1/2}\lVert\mathcal D_N  f\rVert_{L_t^2H_x^1}^2
 \lesssim\Lambda^{-1/2}\eta^2.
\end{align*}
Consequently,
\[
\lVert F^{\pm}_{\ell,\xi}\rVert_{X^{1,-1/4}}
\lesssim\Lambda^{-1/4}\eta.
\]
Next, if $|\mu_{\mathrm{in}}|\gtrsim\Lambda$, then
\[
 \langle\mu_{\mathrm{out}}\rangle^{-1/2}
 \leq 1\lesssim\Lambda^{-1/3}\langle\mu_{\mathrm{in}}\rangle^{1/3}.
\]
Consequently,
\begin{align*}
 \lVert F^{\pm}_{\ell,\zeta}\rVert_{X^{1,-1/4}}^2
 &\lesssim \Lambda^{-1/3}\sum_n\int_{\mathbb R}
 \langle n\rangle^2\theta_N(n)^2
 \langle\zeta+Q_\beta(n)\rangle^{1/3}
 |\widetilde {f^\pm}(n,\zeta)|^2\,d\zeta\\
 &=\Lambda^{-1/3}\lVert\mathcal D_N f\rVert_{X^{1,1/6}}^2
 \lesssim\Lambda^{-1/3}\lVert\mathcal D_N f\rVert_{X^1}^2
 \lesssim\Lambda^{-1/3}\eta^2,
\end{align*}
which implies
\[
 \lVert F^{\pm}_{\ell,\zeta}\rVert_{X^{1,-1/4}}
 \lesssim\Lambda^{-1/6}\eta.
\]
This proves (\ref{5.30}).\par
Next, we consider these two cases $f^+$ and $f^-$ respectively.\par
\underline{(i). The case of $f^-$.}\par
In this case, we have
\[
 \mu_{\mathrm{out}}=\xi-\zeta+Q_\beta(\ell-n),
 \qquad
 \mu_{\mathrm{out}}+\mu_{\mathrm{in}}
 =\zeta+Q_\beta(\ell-n)+Q_\beta(n).
\]
If $|\zeta|\ll K^2$, then due to $|n|\sim K$ and $|\ell|\ll K$ we have
\[
 |\mu_{\mathrm{out}}+\mu_{\mathrm{in}}|\gtrsim K^2,
\]
and hence
$Q_\beta(\ell-n)+Q_\beta(n)\gtrsim K^2$.
Therefore either $|\mu_{\mathrm{out}}|\gtrsim K^2$ or
$|\mu_{\mathrm{in}}|\gtrsim K^2$, and by (\ref{5.30})
\[
 \lVert F^-_{\ell,\zeta}\rVert_{X^{1,-1/4}}
 \lesssim K^{-1/3}\eta.
\]
This gives
\begin{align*}
 \lVert v'_{m,\ell,\zeta}\rVert_{X^{1,3/4}}
 +K\lVert v'_{m,\ell,\zeta}(m+1)\rVert_{L^2}
 \lesssim K^{-1/3}\eta. \label{5.31}\tag{5.31}
\end{align*}
If $|\zeta|\gtrsim K^2$, we simply use (\ref{5.29}):
\[
 \lVert F^-_{\ell,\zeta}\rVert_{X^{1,-1/4}}
 \lesssim\eta,
 \qquad
 \lVert v'_{m,\ell,\zeta}\rVert_{X^{1,3/4}}
 +K\lVert v'_{m,\ell,\zeta}(0)\rVert_{L^2}
 \lesssim\eta.
\]
Note that
\[
 \widetilde v_m(t)
 =\sum_{H\sim K}\sum_\ell\int_{\mathbb R}
 c(\ell,\zeta)v'_{m,\ell,\zeta}\,d\zeta,
\]
where
\begin{align*}
    \#\{H:H\sim K\}\sim O(1). \label{5.32}\tag{5.32}
\end{align*}
This gives
\begin{align*}
 \lVert\widetilde v_m\rVert_{X^{1,3/4}}
 &\lesssim\sum_\ell\int_{|\zeta|\ll K^2}
 |c(\ell,\zeta)|\lVert v'_{m,\ell,\zeta}\rVert_{X^{1,3/4}}\,d\zeta+\sum_\ell\int_{|\zeta|\gtrsim K^2}
 |c(\ell,\zeta)|\lVert v'_{m,\ell,\zeta}\rVert_{X^{1,3/4}}\,d\zeta\\
 &\lesssim\eta K^{-1/3}\sum_\ell
 \int_{|\zeta|\ll K^2}|c(\ell,\zeta)|\,d\zeta+\eta K^{-2/3}
 \int_{|\zeta|\gtrsim K^2}
 \langle\zeta\rangle^{1/3}|c(\ell,\zeta)|\,d\zeta\\
 &\lesssim\eta^3(K^{-1/3}+K^{-2/3})
 K^{4\alpha_1}(1+\log K)^{1/2}\lesssim\eta^3K^{-1/3+4\alpha_1}(1+\log K)^{1/2}.
\end{align*}
Consequently,
\begin{align*}
 \lVert V'_m\rVert_{S_{K,J}}
 \lesssim\lVert\widetilde V_m\rVert_{X^{1,3/4}}
 \lesssim\eta^3K^{-1/3+4\alpha_1}(1+\log K)^{1/2}.
 \label{5.33}\tag{5.33}
\end{align*}\par
Similarly, we also obtain
\begin{align*}
 \lVert V''_m\rVert_{S_{K,J}}
 \lesssim K\lVert g_m\rVert_{L^2}
 \lesssim\eta^3K^{-1/3+4\alpha_1}(1+\log K)^{1/2}.
 \label{5.34}\tag{5.34}
\end{align*}\par
\underline{(ii). The case of $f^+$.}\par
\textup{(a)} If $|\zeta|\geq K^{24\alpha_1}$, we will still use (\ref{5.29}) to get $\lVert F^+_{\ell,\zeta}\rVert_{X^{1,-1/4}}\lesssim\eta$ and we will also use
\begin{align*}
 \sum_\ell\int_{|\zeta|\geq K^{24\alpha_1}}
 |c(\ell,\zeta)|\,d\zeta
 &\leq K^{-8\alpha_1}\sum_\ell\int_{\mathbb R}
 \langle\zeta\rangle^{1/3}|c(\ell,\zeta)|\,d\zeta\lesssim\eta^2K^{-4\alpha_1}(1+\log K)^{1/2}.
\end{align*}

\textup{(b)} If $|\zeta|\leq K^{24\alpha_1}$ and
$|Q_\beta(n+\ell)-Q_\beta(n)|>K^{48\alpha_1}$, then recall that
$\mu_{\mathrm{out}}=\xi+\zeta+Q_\beta(n+\ell)$. Therefore we get
\[
 |\mu_{\mathrm{out}}-\mu_{\mathrm{in}}|
 =|\zeta+Q_\beta(n+\ell)-Q_\beta(\ell)|
 \gtrsim K^{48\alpha_1}.
\]
Hence, by (\ref{5.29}) we will use
\[
 \lVert v'_{m,\ell,\zeta}\rVert_{X^{1,3/4}}
 \lesssim\lVert F^+_{\ell,\zeta}\rVert_{X^{1,-1/4}}
 \lesssim K^{-8\alpha_1}\eta
\]
and we will also use
\[
 \sum_\ell\int_{|\zeta|\leq K^{24\alpha_1}}
 |c(\ell,\zeta)|\,d\zeta
 \lesssim\eta^2K^{4\alpha_1}(1+\log K)^{1/2}.
\]

\textup{(c)} If $|\zeta|\leq K^{24\alpha_1}$ and
$|Q_\beta(n+\ell)-Q_\beta(n)|<K^{48\alpha_1}$, then we first denote
\[
 \mathcal C_\ell
 =\{n\in\mathbb Z^4:|n|\sim K,
 |Q_\beta(n+\ell)-Q_\beta(n)|<K^{48\alpha_1}\}.
\]
Note that
\[
 Q_\beta(n+\ell)-Q_\beta(n)
 =2\sum_{j=1}^4\beta_jn_j\ell_j+Q_\beta(\ell)
 \sim\langle n,\ell\rangle_\beta+Q_\beta(\ell),
\]
so it's easy to see that
\[
 \#\mathcal C_\ell\lesssim K^3
 \left(1+\frac{K^{48\alpha_1}}{|\ell|}\right)
 \lesssim K^{3+48\alpha_1}.
\]
To better track the gain from the smallness of $\#\mathcal C_\ell$, we introduce a small number $\delta_K <1$ satisfying
\[
 \delta_K K^4=K^{3+48\alpha_1},
 \qquad\text{i.e.}\quad\delta_K=K^{-1+48\alpha_1}.
\]
(Note that this $\delta_K$ is different from the $\delta$ in the previous argument regarding the term $\mathcal{N}_2^\prime$.)\par
Now it turns out that we will have the following improvement in this case:
\begin{align*}
 \mbox{If }0<\nu\le\frac{1}{2}\left(1-\frac{r_0}{p_0}\right)\mbox{, then }\lVert w\rVert_{S_{K,I_m}}
 \lesssim(K^{-1+48\alpha_1})^\nu
 \lVert w\rVert_{X^{1,3/4}(I_m)}.\label{5.35}\tag{5.35}
\end{align*}
Indeed, by (\ref{2.12}), we first have
\[
 \lVert w\rVert_{L^{r_0}_{t,x}(I_m)}
 \lesssim K^{2-6/r_0}\lVert w\rVert_{X^{0,3/4}(I_m)}.
\]
On the other hand, we have
\begin{align*}
 \lVert w\rVert_{L^\infty_{t,x}(I_m)}
 &\lesssim(\#\mathcal C_\ell)^{1/2}
 \lVert w\rVert_{L_t^\infty L_x^2(I_m)}\lesssim(K^{3+48\alpha_1})^{1/2}
 \lVert w\rVert_{X^{0,3/4}(I_m)}
 \lesssim(\delta_K K^4)^{1/2}\lVert w\rVert_{X^{0,3/4}(I_m)}.
\end{align*}
Then, for every $p\in[p_0,12]$, we interpolate as follows:
\begin{align*}
 \lVert w\rVert_{L^p_{t,x}(I_m)}
 &\leq\lVert w\rVert_{L^{r_0}_{t,x}(I_m)}^{r_0/p}
 \lVert w\rVert_{L^\infty_{t,x}(I_m)}^{1-r_0/p}\lesssim K^{2-6/p}\,\delta_K^{\frac12(1-r_0/p)}\lVert w\rVert_{X^{0,3/4}(I_m)}.
\end{align*}
It follows that
\begin{align*}
 K^{6/p-1}\lVert w\rVert_{L^p_{t,x}(I_m)}
 &\lesssim K\delta_K^{\frac12(1-r_0/p)}
 \lVert w\rVert_{X^{0,3/4}(I_m)}\lesssim\delta_K^{\frac12(1-r_0/p)}
 \lVert w\rVert_{X^{1,3/4}(I_m)}.
\end{align*}
Therefore, for $\nu\leq\frac12(1-r_0/p_0)\leq\frac12(1-r_0/p)$, we have
\begin{equation*}
 \lVert w\rVert_{S_{K,I_m}}
 =\sup_{p_0\leq p\leq12}K^{6/p-1}\lVert w\rVert_{L^p_{t,x}}
 \lesssim\delta_K^\nu\lVert w\rVert_{X^{1,3/4}(I_m)},
\end{equation*}
which is exactly (\ref{5.35}). Frow now on, we pick $\displaystyle{\nu=\frac{1}{1000}}$. Since $\frac12(1-r_0/p_0)=a/8=1/800$, we see that $\displaystyle{\nu=\frac{1}{1000}}$ indeed satisfies the assumption in (\ref{5.35}).\par
Next, we denote
\[
 F^+_{\ell,\zeta,\mathcal C_\ell}
 \triangleq P_K\mathcal D_N \left(e^{i(\ell\cdot x+\zeta t)}
 P_{\mathcal C_\ell}f^+(t,x)\right),
\]
and define $v'_{m,\ell,\zeta,\mathcal C_\ell}$ and
$v''_{m,\ell,\zeta,\mathcal C_\ell}$ analogously. As in (\ref{5.29}), we still have
\[
 \lVert v'_{m,\ell,\zeta,\mathcal C_\ell}\rVert_{X^{1,3/4}(I_m)}
 \lesssim\lVert F^+_{\ell,\zeta,\mathcal C_\ell}\rVert_{X^{1,-1/4}(I_m)}
 \lesssim\eta.
\]
Consequently, by (\ref{5.35}), we get
\[
 \lVert v'_{m,\ell,\zeta,\mathcal C_\ell}\rVert_{S_{K,I_m}}
 \lesssim\eta\delta_K^\nu
 =\eta K^{-\nu(1-48\alpha_1)}.
\]
Combining \textup{(a)}--\textup{(c)}, we obtain
\begin{align*}
 \lVert v'_m\rVert_{S_{K,J}}
 &\lesssim\left\lVert\sum_H\sum_{\ell\neq0}\int_{\mathbb R}
 c(\ell,\zeta)v'_{m,\ell,\zeta}\,d\zeta\right\rVert_{S_{K,J}}\\
 &\lesssim\sum_{\ell\neq0}\int_{|\zeta|\geq K^{24\alpha_1}}
 |c(\ell,\zeta)|\cdot\lVert v'_{m,\ell,\zeta}\rVert_{X^{1,3/4}}\,d\zeta+\sum_{\ell\neq0}\int_{|\zeta|\leq K^{24\alpha_1}}
 |c(\ell,\zeta)|\cdot
 \lVert v'_{m,\ell,\zeta}\rVert_{X^{1,3/4}}
 \mathbf1_{[n\notin\mathcal C_\ell]}\,d\zeta\\
 &\quad+\sum_{\ell\neq0}\int_{|\zeta|\leq K^{24\alpha_1}}
 |c(\ell,\zeta)|\cdot
 \lVert v'_{m,\ell,\zeta,\mathcal C_\ell}\rVert_{S_{K,I_m}}
 \mathbf1_{[n\in\mathcal C_\ell]}\,d\zeta \label{5.36}\tag{5.36}\\
 &\lesssim\eta^3K^{-4\alpha_1}(1+\log K)^{1/2}
 +\eta^3K^{-4\alpha_1}(1+\log K)^{1/2}+\eta^3K^{4\alpha_1-\nu(1-48\alpha_1)}
 (1+\log K)^{1/2}\\
 &=\eta^3(1+\log K)^{1/2}
 \left[K^{-4\alpha_1}+K^{4\alpha_1-\nu(1-48\alpha_1)}\right],
\end{align*}
where we use that $v'_m$ is supported in $t\in I_m$. On the other hand, we decompose as in (\ref{5.36}) and estimate
\begin{align*}
 \lVert v''_m\rVert_{S_{K,J}}
 &\lesssim\left\lVert\sum_H\sum_{\ell\neq0}\int_{\mathbb R}
 c(\ell,\zeta)v''_{m,\ell,\zeta}\,d\zeta\right\rVert_{S_{K,J}}\\
 &\lesssim\sum_{\ell\neq0}\int_{|\zeta|\geq K^{24\alpha_1}}
 |c(\ell,\zeta)|\cdot K\lVert g_{m,\ell,\zeta}\rVert_{L^2}\,d\zeta+\sum_{\ell\neq0}\int_{|\zeta|\leq K^{24\alpha_1}}
 |c(\ell,\zeta)|\cdot K\lVert g_{m,\ell,\zeta}\rVert_{L^2}\,d\zeta\\
 &\quad+\sum_{\ell\neq0}\int_{|\zeta|\leq K^{24\alpha_1}}
 |c(\ell,\zeta)|\,(1+|J|)^{1/2}\delta_K^\nu
 K\lVert g_{m,\ell,\zeta}\rVert_{L^2}\,d\zeta,
\end{align*}
where we used the facts that 
\[
 \lVert\mathbf1_{[m+1,+\infty)}e^{it\Delta}g\rVert_{S_{K,J}}
 \lesssim K\lVert g\rVert_{L^2}
\]
due to (\ref{4.3}) and also if $n\in\mathcal C_\ell$, then
\begin{align*}
 \lVert\mathbf1_{[m+1,+\infty)}e^{it\Delta}g\rVert_{S_{K,J}}
 &\lesssim\left(\sum_{j:I_j\cap J\neq\varnothing}
 \lVert e^{it\Delta}g\rVert_{S_{K,I_j}}^2\right)^{1/2}\\
 &\lesssim\left(\sum_{j:I_j\cap J\neq\varnothing}
 (\delta_K^\nu K\lVert g\rVert_{L^2})^2\right)^{1/2}\lesssim(1+|J|)^{1/2}\delta_K^\nu K\lVert g\rVert_{L^2},
\end{align*}
where for the second inequality, we used (\ref{5.35}), controlling by $H^1$ instead of
$X^{1,3/4}$. Then
\begin{align*}
 \lVert v''_m\rVert_{S_{K,J}}
 &\lesssim\eta^3K^{-4\alpha_1}(1+\log K)^{1/2}
 +\eta^3K^{-4\alpha_1}(1+\log K)^{1/2}+\eta^3K^{4\alpha_1+\gamma/2-\nu(1-48\alpha_1)}
 (1+\log K)^{1/2}.
\end{align*}
Therefore,
\begin{align*}
 \lVert v'_m\rVert_{S_{K,J}}+\lVert v''_m\rVert_{S_{K,J}}
 &\lesssim\eta^3(1+\log K)^{1/2}\left[K^{-4\alpha_1}
 +K^{4\alpha_1+\gamma/2-\nu(1-48\alpha_1)}\right].\label{5.37}\tag{5.37}
\end{align*}

Combining both cases of $f^\pm$, namely (\ref{5.33}), (\ref{5.34}), and (\ref{5.37}), and
summing over time, we conclude
\begin{align*}
 &\left\lVert\sum_mV'_m\right\rVert_{S_{K,J}}
 +\left\lVert\sum_mV''_m\right\rVert_{S_{K,J}}\lesssim\eta^3(1+\log K)^{1/2}
 \left[K^{-1/3+\gamma+4\alpha_1}+K^{\gamma-4\alpha_1}
 +K^{4\alpha_1+3\gamma/2-\nu(1-48\alpha_1)}\right].
\end{align*}
Recall that we already fixed $\nu=10^{-3}$, $\alpha_1=10^{-5}$ and $\gamma=10^{-7}$.
\[
 0<\nu\leq\frac1{1000}\le\frac{1}{2}\left(1-\frac{r_0}{p_0}\right)=\frac{a}{8}=\frac{1}{800}
\]
Then we have
$$
\begin{cases}
 \frac13-4\alpha_1-\gamma>\frac14,\\
 4\alpha_1-\gamma=3.99\alpha_1,\\
 \nu(1-48\alpha_1)-4\alpha_1-\frac32\gamma>0.95\nu\geq95\alpha_1.
\end{cases}
$$
Using $(1+\log K)^{1/2}\lesssim K^{\alpha_1}$, we get
\[
 \left\lVert\sum_mV'_m\right\rVert_{S_{K,J}}
 +\left\lVert\sum_mV''_m\right\rVert_{S_{K,J}}
 \lesssim\eta^3K^{-2\alpha_1},
 \qquad|J|\leq K^\gamma.
\]
Consequently,
\begin{align*}
 A_K(T)\lesssim\eta^3K^{-2\alpha_1}.\label{5.38}\tag{5.38}
\end{align*}
Finally, combining (\ref{5.18}), (\ref{5.21}), (\ref{5.22}), (\ref{5.23}) and (\ref{5.38}), we conclude that
\[
 A_K(T)\lesssim a_K+\eta^3K^{-\alpha}
 +\eta\sum_M\min\left(\frac MK,\frac KM\right)^c A_M(T)^2,
\]
where
$$
\begin{cases}
c&= \displaystyle{\min\left\{\frac{1/8-2a-\gamma}{3},
                 \frac{1}{30}-\gamma\right\}>0,}\\[10pt]
\alpha&= \displaystyle{\min\left\{\frac{1/8\cdot\alpha_1}{2},
                      \frac{a_{22}-\gamma}{2},2\alpha_1\right\}>0,}
\end{cases}
$$
The choice of $c$ follows from (\ref{5.18}) and (\ref{5.23}), while the choice
of $\alpha$ follows from (\ref{5.21}), (\ref{5.22}), and (\ref{5.38}). Also note that $\gamma=10^{-7}$ is small enough to make sure that both $c,\alpha>0$. This proves (\ref{5.3}). Without loss of generality, we can further require
$0<c<\alpha$.

Now we are ready to use Lemma 5.2. Denote
\[
 c_K=a_K+\eta^3K^{-\alpha}.
\]
Then lemma 5.2 gives that
\[
 A_K\lesssim\sup_M\left[
 \min\left(\frac MK,\frac KM\right)^{c'}
 (a_M+\eta^3M^{-\alpha})\right]\lesssim\eta,
\]
where $c^\prime<c$ and
\[
 a_M=\begin{cases}
 M\lVert P_M\mathcal D_N f\rVert_{L^2},&M\geq N\\
 \eta,&M<N
 \end{cases}.
\]

If $K\geq N$, we rewrite
\begin{align*}
 A_K\lesssim{}&
 \sup_{M\geq N}\min\left(\frac MK,\frac KM\right)^{c'}
 M\lVert P_M\mathcal Df\rVert_{L^2}+\sup_{M<N}\min\left(\frac MK,\frac KM\right)^{c'}
 \eta
 +\eta^3\sup_M\min\left(\frac MK,\frac KM\right)^{c'}
 M^{-\alpha}.\\
 \triangleq&{\mathrm{(I)}}+{\mathrm{(II)}}+{\mathrm{(III)}}
\end{align*}
For \textup{(I)},
\[
 \mathrm{(I)}\lesssim\sum_{M\geq N}
 \min\left(\frac MK,\frac KM\right)^{c'}
 M\lVert P_M\mathcal Df\rVert_{L^2}.
\]
For \textup{(II)}, we must have $M<N\leq K$, and hence
\[
 \min\left(\frac MK,\frac KM\right)^{c'}
 =\left(\frac MK\right)^{c'}
 \qquad\textup{and}\qquad
 \mathrm{(II)}=\eta\sup_{M<N}\left(\frac MK\right)^{c'}
 \leq\eta\left(\frac NK\right)^{c'}.
\]
For \textup{(III)},
\begin{align*}
 \mathrm{(III)}
 &\lesssim\eta^3\sup_{M\leq K}
 \min\left(\frac MK,\frac KM\right)^{c'}M^{-\alpha}+\eta^3\sup_{M\geq K}
 \min\left(\frac MK,\frac KM\right)^{c'}M^{-\alpha}.\\
 &\lesssim\eta^3\left[\sup_{M\leq K}\frac{M^{c'-\alpha}}{K^{c'}}+\sup_{M\geq K}\frac{K^{c'}}{M^{c'+\alpha}}\right]\lesssim\eta\, K^{-c^\prime},
\end{align*}
where we also used the fact that $c^\prime<\alpha$. To sum up, for $K\geq N$,
\[
 A_K\lesssim\eta K^{-c'}
 +\sum_{M\geq N}\min\left(\frac MK,\frac KM\right)^{c'}
 \bigl(M\lVert P_M\mathcal Df\rVert_{L^2}\bigr)
 +\eta\left(\frac NK\right)^{c'}.
\]
Denote
\[
 \widetilde C_M\triangleq M\lVert P_M\mathcal Df\rVert_{L^2},
 \qquad M\geq N.
\]
Then
\[
 A_K\lesssim\eta K^{-c'}
 +\sum_{M\geq N}\min\left(\frac MK,\frac KM\right)^{c'}
 \widetilde C_M+\eta\left(\frac NK\right)^{c'}.
\]
Since 
\[
 \sup_K\sum_{M\geq N}\min\left(\frac MK,\frac KM\right)^{c'}<+\infty
 \qquad\textup{and}\qquad
 \sup_M\sum_{K\geq N}\min\left(\frac MK,\frac KM\right)^{c'}<+\infty,
\]
we can apply Schur's lemma and obtain
\[
 \sum_{K\geq N}\left|
 \sum_{M\geq N}\min\left(\frac MK,\frac KM\right)^{c'}
 \widetilde C_M\right|^2
 \lesssim\sum_{M\geq N}|\widetilde C_M|^2.
\]
Therefore,
\begin{align*}
 \sum_{K\geq N}A_K^2\lesssim\eta^2
 +\sum_{M\geq N}\widetilde C_M^2\sim\eta^2+\lVert\mathcal Df\rVert_{H^1}^2
 \sim\eta^2.
\end{align*}
In summary, We have concluded that
\[
 A_K\lesssim\eta,\qquad\sum_{K\geq N}A_K^2\lesssim\eta^2.
\]
\end{proof}

\section{Proof of the Main Theorem}

The proof of the main theorem relies on Lemma 6.1 and its corollary below.
\begin{lemma}
Let $u$ be a solution to (\ref{2.1}) such that $E[u]\lesssim\eta^4$.
Choose $N$ such that
$\lVert u(0)\rVert_{H^s}\sim\eta N^{s-1}$.
Then $\lVert\mathcal D_Nu(0)\rVert_{H^1}\lesssim\eta$.
Furthermore,
\[
 \lVert u(t)\rVert_{H^s}\lesssim\eta N^{s-1}
 \qquad\text{for }0\le t\le N^\gamma.
\]
\end{lemma}
\begin{proof}
First,
\begin{align*}
 \lVert\mathcal D_Nu(0)\rVert_{H^1}
 &\sim\lVert\nabla\mathcal D_Nu(0)\rVert_{L^2}
       +\lVert\mathcal D_Nu(0)\rVert_{L^2}\\
 &\sim\lVert P_{\le N}u(0)\rVert_{H^1}
       +\biggl\lVert |k|\biggl|\frac{k}{N}\biggr|^{s-1}
                        \widehat u(0)\biggr\rVert_{L^2}
       +\biggl\lVert\biggl|\frac{k}{N}\biggr|^{s-1}
                        \widehat u(0)\biggr\rVert_{L^2}\\
 &\lesssim\eta+\eta\sim\eta,
\end{align*}
where the three terms in the last estimate are bounded respectively by
\[
 E[u]^{1/4}\lesssim\eta,\qquad
 \frac{1}{N^{s-1}}\lVert\nabla^su\rVert_{L^2},\qquad
 \frac{1}{N^{s-1}}\lVert\nabla^{s-1}u\rVert_{L^2}.
\]
Moreover, by Proposition 2.9,
\[
 \lVert u\rVert_{X^1[0,1]}\lesssim\eta,
 \qquad
 \lVert u\rVert_{X^s[0,1]}
 \lesssim\lVert u(0)\rVert_{H^s}\lesssim\eta N^{s-1}.
\]
Then
\begin{align*}
 \lVert\mathcal D_Nu\rVert_{X^1[0,1]}
 &\lesssim\lVert\mathcal D_NP_{\le N}u\rVert_{X^1([0,1])}
          +\lVert\mathcal D_NP_{>N}u\rVert_{X^1([0,1])}\lesssim\lVert u\rVert_{X^1[0,1]}
          +N^{-(s-1)}\lVert u\rVert_{X^s[0,1]}\lesssim\eta,
\end{align*}
since $\langle k\rangle\theta_N(k)
\lesssim_sN^{-(s-1)}\langle k\rangle^s$ on the high frequencies.
Therefore,
\[
 \sup_{0\le t\le1}\lVert\mathcal D_Nu(t)\rVert_{H^1}
 \lesssim\lVert\mathcal D_Nu\rVert_{X^1[0,1]}\lesssim\eta.
\]
In addition,
\begin{align*}
 A_K(1)
 &=\sup_{\substack{J\subset[0,1]\\|J|\le K^\gamma}}
     \lVert P_K\mathcal D_Nu\rVert_{S_{K,J}}
 =\sup_{J\subset[0,1]}\lVert P_K\mathcal D_Nu\rVert_{S_{K,J}}=\sup_{p_0\le p\le12}
     K^{6/p-1}\lVert P_K\mathcal D_Nu\rVert_{L_{t,x}^p([0,1])}\\&
    \le\sup_{p_0\le p\le12}
     K^{6/p-1}\lVert P_K\mathcal D_Nu\rVert_{L_{t,x}^p([0,1])}\lesssim\lVert P_K\mathcal D_Nu\rVert_{X^1[0,1]}
 \lesssim\eta<1.
\end{align*}

Next, we will use a bootstrap argument to show
\[
 \sup_{0\le t\le N^\gamma}\lVert\mathcal D_Nu(t)\rVert_{H^1}
 \lesssim\eta.
\]
In fact, we can choose a large constant $D$, independent of $\eta$, such that
\[
 \sup_{0\le t\le1}\lVert\mathcal D_Nu(t)\rVert_{H^1}\le D\eta.
\]
Now assume, for some $0<T\le N^\gamma$, that
\[
 \sup_{0\le t\le T}\lVert\mathcal D_Nu(t)\rVert_{H^1}\le D\eta,
 \qquad A_K(T)\le1.
\]
Applying Corollary 3.3 and Proposition 5.1, we obtain
\[
 \text{(i) }A_K(T)\lesssim\eta\ll1,
 \qquad
 \text{(ii) }|E_\beta[\mathcal D_Nu(t)]-E_\beta[\mathcal D_Nu(0)]|\lesssim_D\eta^4
 \quad(0<t<T).
\]
Since
\[
 E_\beta[\mathcal D_Nu(0)]
 \sim\lVert\nabla \mathcal D_Nu(0)\rVert_{L^2}^2+\lVert \mathcal D_Nu(0)\rVert_{L^4}^4
 \lesssim\lVert \mathcal D_Nu(0)\rVert_{H^1}^2+\lVert \mathcal D_Nu(0)\rVert_{H^1}^4\lesssim\eta^2,
\]
we get 
$$E_\beta[\mathcal D_Nu(t)]\lesssim\eta^2,$$
with coefficient of $\eta^2$
on the right-hand side much smaller than $D$.
Then, for $0<t<T$,
\begin{align*}
 \lVert \mathcal D_Nu(t)\rVert_{H^1}^2
 &\sim\lVert \mathcal D_Nu(t)\rVert_{L^2}^2+\lVert\nabla \mathcal D_Nu(t)\rVert_{L^2}^2\\
 &\lesssim \left(\lVert u(t)\rVert_{L^2}^2
          +N^{-2}\lVert\nabla\mathcal D_Nu(t)\rVert_{L^2}^2\right)+E_\beta[\mathcal D_Nu(t)]\\
 &\lesssim \left(\lVert u(0)\rVert_{L^2}^2
          +N^{-2}E_\beta[\mathcal D_Nu(t)]\right)+E_\beta[\mathcal D_Nu(t)]
 \lesssim_D\eta^2\ll D^2\eta^2.
\end{align*}
Namely,
\[
 \sup_{0<t<T}\lVert\mathcal D_Nu(t)\rVert_{H^1}\ll D\eta.
\]
By bootstrap, we can therefore extend the estimate
\[
 \sup_{0\le t\le T}\lVert\mathcal D_Nu(t)\rVert_{H^1}\le D\eta
\]
to $T=N^\gamma$. Finally, this implies
\[
 \lVert u(t)\rVert_{H^s}
 \lesssim N^{s-1}\lVert\mathcal D_Nu(t)\rVert_{H^1}
 \lesssim\eta N^{s-1}
 \qquad(0<t<N^\gamma).
\]
\end{proof}

\begin{cor}
There exists a constant $\Lambda$, possibly depending on $\eta$, such that
the following holds for every $N$. If $\|u(t)\|_{H^s} \le N^{s-1}$
at some time $t$, then
$$
\|u(t_0)\|_{H^s} \le (\Lambda N)^{s-1}
$$
for all $t_0$ satisfying $|t_0-t| \le N^\gamma/\Lambda$.
\end{cor}
\begin{proof}
By conservation of mass and energy, $\|u(t)\|_{H^1}\lesssim\eta$.
Considering the operator $\mathcal{D}_M$ and using the hypothesis at time $t$, we obtain
$$
\|\mathcal D_M u(t)\|_{H^1}
\lesssim \|u(t)\|_{H^1}+M^{1-s}\|u(t)\|_{H^s}
\lesssim \eta+\left(\frac{N}{M}\right)^{s-1}.
$$
Choose $M\ge N$ with $M\sim\eta^{-1/(s-1)}N$, so that
$\|\mathcal D_M u(t)\|_{H^1}\lesssim\eta$.
Applying Lemma~6.1 with initial time $t$ yields
$$
\|u(t_0)\|_{H^s}
\lesssim M^{s-1}\|\mathcal D_M u(t_0)\|_{H^1}
\lesssim \eta M^{s-1}
\lesssim N^{s-1}
\qquad\text{for } |t_0-t|<M^\gamma.
$$
Since $M\ge N$, the claim follows by taking $\Lambda>1$
sufficiently large.
\end{proof}

With Corollary 6.2, we are now ready to finish the proof of Theorem 1.1. 
\begin{proof}[Proof of Theorem 1.1]
Let $\lVert u(0)\rVert_{H^s}=A$. For every $m\in\mathbb Z^+$ such that
$\Lambda^{m(s-1)}\ge A$, choose the smallest time $t_m>0$ such that
$\lVert u(t)\rVert_{H^s}\ge\Lambda^{m(s-1)}$.
Apply Corollary 6.2 with $N=\Lambda^m$. Then
\[
 t_{m+1}-t_m\ge\Lambda^{m\gamma-1},
 \qquad\text{hence}\qquad t_m\gtrsim\Lambda^{m\gamma}.
\]
Consequently, for every $t>0$ with $\lVert u(t)\rVert_{H^s}\gg A$,
choose the largest $m$ such that
$\lVert u(t)\rVert_{H^s}\ge\Lambda^{m(s-1)}$.
Then $t\ge t_m\gtrsim\Lambda^{m\gamma}$, and hence
\[
 \lVert u(t)\rVert_{H^s}
 \le\Lambda^{(m+1)(s-1)}
 \lesssim\Lambda^{m(s-1)}
 \lesssim t^{(s-1)/\gamma}.
\]
Finally,
\[
 \displaystyle
 \lVert u(t)\rVert_{H^s(\mathbb T_\beta^4)}
 \lesssim\max\bigl(\lVert u(0)\rVert_{H^s(\mathbb T_\lambda^4)},
                    |t|^{(s-1)/\gamma}\bigr).
\]
\end{proof}

\section{Appendix}

In the appendix, we illustrate an example to show that Boratko's conjecture in his PhD thesis is not true. First, we recall his conjecture\cite[Conjecture~2]{Boratko18}.
\begin{conjecture}{} (Decoupled long-time Strichartz).
\textit{For almost every $\mathbb{T}_\lambda^4$, we have}
\begin{align*}
\left\|e^{it\Delta_\beta}P_N f\right\|_
{L_t^q([0,T])L_x^{q'}(\mathbb{T}_\lambda^4)}
\lesssim_\varepsilon
N^\varepsilon
\left(1+N^{2-\frac{2}{q}-\frac{4}{q'}}\right)
\left[
1+\left(\frac{T}{N^{\theta(q,q')}}\right)^{\frac{1}{q}}
\right]
\|P_N f\|_{L^2}\label{7.1}\tag{7.1}
\end{align*}
\textit{and there is some $\kappa>0$ such that}
\begin{align*}
\min_{5\le q'\le 12}\theta(7/4,q')=\kappa.
\end{align*}
\end{conjecture}

This conjectured estimate already fails on the unit time interval $[0,1]$
for $(q,q')=(7/4,7)$. Indeed, at frequency $K$, it predicts an upper
bound of order $K^{2/7+\varepsilon}$ for $L^2$-normalized data on a unit-time length, since $2-2/q-4/{q'}=2/7$ in this case.
We obtain a lower bound of order $K^{3/7}$ by choosing many frequencies
whose phases stay close throughout $t\in[0,1]$.

To construct the example, we fix a large dyadic $K$. Let $n\in\mathbb Z^4$ be around the annulus $|n|\sim K$. Therefore the values
\[
Q_\beta(n)=\sum_{j=1}^4\beta_j n_j^2
\]
lie in an interval of length $O_\beta(K^2)$. Dividing this interval into subintervals of length at most $1/10$ and applying the pigeonhole
principle, we find a subset $E$ of the annulus $|n|\sim K$, where $\# E\gtrsim_\beta K^2$ and there exists a number $\lambda$ such that
\[
|Q_\beta(n)-\lambda|\le \tfrac{1}{10}
\qquad\text{for every }n\in E.
\]
Set
\[
f_E(x)=|E|^{-1/2}\sum_{n\in E}e^{in\cdot x}.
\]
By orthogonality, $\|f_E\|_{L^2}\sim 1$. Our choice of $E$ also
ensures that $f_E=P_Kg$ for some $g$ with $\|g\|_{L^2}\lesssim 1$.

To obtain a pointwise lower bound, write
\[
e^{it\lambda}\big(e^{it\Delta_\beta}f_E\big)(x)
=|E|^{-1/2}\sum_{n\in E}
  e^{i(n\cdot x-t(Q_\beta(n)-\lambda))}.
\]
Since $|n|\lesssim K$, we may choose $c>0$ so that
$|n\cdot x|\le 1/10$ whenever $|x|\le c/K$. For $0\le t\le 1$,
we also have $|t(Q_\beta(n)-\lambda)|\le 1/10$. Thus each summand
has real part at least $\cos(1/5)$, since
\[
 |n\cdot x-t(Q_\beta(n)-\lambda)|
 \le |n||x|+t|Q_\beta(n)-\lambda|
 \le \tfrac15.
\]
and hence
\[
\big|\big(e^{it\Delta_\beta}f_E\big)(x)\big|
\ge \cos(1/5)|E|^{1/2}
\gtrsim K
\qquad \mbox{for every }0\le t\le 1,\ |x|\le c/K.
\]
Since the ball $|x|\le c/K$ has volume comparable to $K^{-4}$, we get that for every $t\in[0,1]$,
\[
\|e^{it\Delta_\beta}f_E\|_{L_x^7(\mathbb T^4)}
\gtrsim_\beta K(K^{-4})^{1/7}=K^{3/7}.
\]
Taking the $L_t^{7/4}$ norm over $[0,1]$ gives the same lower bound,
\[
\|e^{it\Delta_\beta}f_E\|_{L_t^{7/4}([0,1])L_x^7(\mathbb T^4)}
\gtrsim_\beta K^{3/7}.
\]
Noticing that the above argument holds for all $\beta$ gives a contradiction to (\ref{7.1}) as $K\to\infty$.

\section*{Acknowledgements}

The author thanks Yu Deng and Andrea R. Nahmod for suggesting this problem
and thanks Yu Deng and Haitian Yue for helpful discussions. Deng's work on the
three-dimensional energy-critical NLS provided the framework for the
proof presented here. The author also thanks Michael Boratko, whose
doctoral thesis identified several difficulties in extending this
approach to the four-dimensional energy-critical equation.

\section*{AI Use Disclosure}

The author used ChatGPT to help construct the counterexample to
Boratko's conjecture presented in the appendix. ChatGPT also assisted
with language editing, bibliographic checks and checking calculations. The author carried out all the calculations and wrote all the proofs. The author takes full responsibility
for the mathematical arguments and the final text.


\end{document}